\documentclass[11pt,reqno]{amsart}
\usepackage[letterpaper,textwidth=6.25in,textheight=9.15in,centering]{geometry}
\usepackage[T1]{fontenc}
\usepackage{amsmath,amssymb,mathtools}
\usepackage{lmodern,mathpazo}
\usepackage{microtype}
\usepackage{tikz}
\usetikzlibrary{arrows.meta,calc}
\usepackage{enumitem,needspace}
\definecolor{water}{RGB}{15,96,116}
\definecolor{slate}{RGB}{59,68,78}
\definecolor{point}{RGB}{151,60,28}
\usepackage[colorlinks,linkcolor=water,citecolor=water,urlcolor=water,
  pdftitle={High spots and nodal lines in sloshing with a rigid lid},
  pdfauthor={Zongyuan Li}]{hyperref}
\usepackage{bookmark}
\newtheorem{theorem}{Theorem}[section]

\newtheorem{lemma}[theorem]{Lemma}
\theoremstyle{remark}

\numberwithin{equation}{section}
\newcommand{\R}{\mathbb R}
\newcommand{\Ss}{\mathbb S}
\newcommand{\HH}{\mathcal H}
\newcommand{\la}{\lambda}
\newcommand{\p}{\partial}
\newcommand{\dd}{\,d}
\newcommand{\one}{\mathbf{1}}
\newcommand{\abs}[1]{\lvert #1\rvert}
\newcommand{\norm}[1]{\lVert #1\rVert}
\DeclareMathOperator{\dist}{dist}
\newcommand{\art}[2]{\href{https://doi.org/#1}{#2}}
\setlist[enumerate]{label=\textup{(\alph*)},leftmargin=2.15em,topsep=4pt,itemsep=3pt,parsep=0pt}
\allowdisplaybreaks[1]

\begin{document}

\title[Sloshing with a rigid lid]{High spots and nodal lines in sloshing\\ with a rigid lid}
\author[Z. Li]{Zongyuan Li}
\address{Department of Mathematics, City University of Hong Kong, Kowloon Tong, Hong Kong SAR}
\email{zongyuan.li@cityu.edu.hk}
\thanks{Z. Li was partially supported by the Hong Kong RGC grant ECS 21307225 and the NSFC grant 12501275.}

\date{}
\subjclass[2020]{35B40, 35J25, 35P05, 76B15}
\keywords{Sloshing, mixed Steklov--Neumann problem, high spots, nodal lines, asymptotic expansion}

\begin{abstract}
In an uncovered cylinder of simply connected cross-section, a fundamental sloshing mode attains its greatest wave height on the wall, and its nodal line meets the wall orthogonally. Partially covering a three-dimensional tank with a horizontal rigid lid changes both behaviors: vertical motion is blocked under the lid, yet the liquid moves freely across its rim. This transition creates a logarithmic singularity along the lid edge. Consequently, the \emph{high spots} (points of greatest wave height) of every mode are repelled strictly into the opening. Moreover, at any simple zero on the rim, the nodal line continues beneath the lid as a $C^1$ curve of zero pressure oscillation: the crossing is $C^2$ if and only if orthogonal, whereas any oblique nodal line bends towards the inward normal with infinite curvature.
\end{abstract}

\maketitle

\section{Introduction}

The \emph{sloshing problem} concerns the natural standing oscillations of an inviscid, incompressible liquid under gravity in a rigid container with a free surface. Studied since nineteenth-century hydrodynamics \cite{Guthrie,Rayleigh}, sloshing is of wide practical importance in marine vessels, storage reservoirs, and liquid-propellant spacecraft, where resonant fluid oscillations can generate large hydrodynamic loads \cite{Abramson}. 

\begin{figure}[!hb]
\centering
\begin{tikzpicture}[x=1cm,y=.90cm,>=Stealth,line cap=round,font=\small]
  \node[left] at (-.10,0) {\phantom{$z=0$}};
  \path[fill=water!7] (0,0) .. controls (-.45,-.52) and (-.25,-1.26) .. (.65,-1.52)
    .. controls (2.20,-1.95) and (4.70,-1.12) .. (6.50,-1.46)
    .. controls (7.35,-1.62) and (7.58,-.68) .. (7.20,0) -- cycle;
  \draw[thick] (0,0) .. controls (-.45,-.52) and (-.25,-1.26) .. (.65,-1.52)
    .. controls (2.20,-1.95) and (4.70,-1.12) .. (6.50,-1.46)
    .. controls (7.35,-1.62) and (7.58,-.68) .. (7.20,0);
  \draw[fill=slate!24] (0,0) rectangle (2.20,.15);
  \draw[fill=slate!24] (5.00,0) rectangle (7.20,.15);
  \draw[water,very thick] (2.20,0)--(5.00,0);
  \draw[slate,densely dashed,thin] (7.30,0)--(7.95,0) node[right] {$z=0$};
  \foreach \x in {2.20,5.00}{
    \fill[point] (\x,0) circle(1.65pt);
    \node[below=2pt] at (\x,0) {$\Gamma$};}
  \node at (1.10,.39) {lid $K$};
  \node at (6.10,.39) {lid $K$};
  \node[water] at (3.60,.28) {free surface $F$};
  \node at (3.60,-.78) {$\Omega$};
  \node at (.45,-.78) {$W$};
\end{tikzpicture}
\vspace{-5pt}
\caption{Vertical cross-section of a partially covered container at rest.}
\label{fig:tank}
\end{figure}
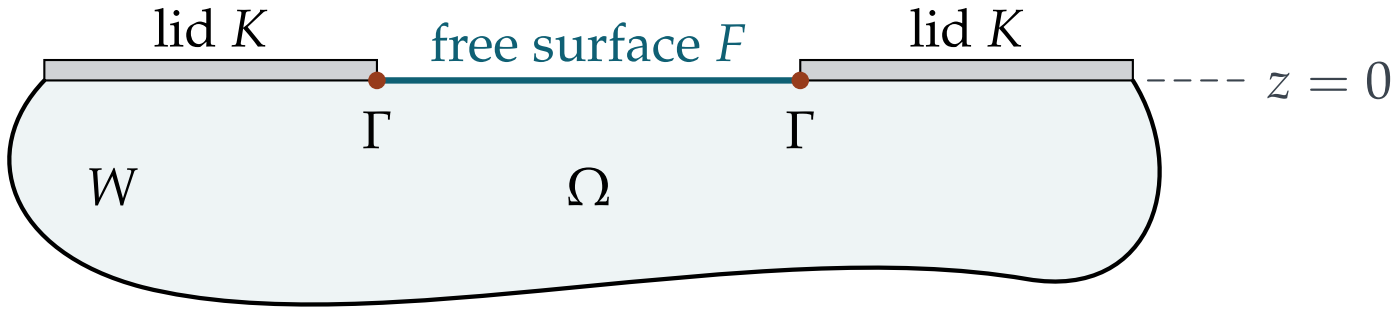

One way to suppress sloshing is to install baffles inside the tank. In this paper, we study sloshing in a three-dimensional container whose flat top is partially covered by a horizontal rigid lid---a configuration that models both anti-slosh baffles in propellant tanks \cite{BE} and oscillations beneath an ice cover with an opening \cite{KK,KKfull}. Let $\Omega\subset\{X=(s,z)\in\R^2\times\R:z<0\}$ be the bounded, connected Lipschitz domain occupied by the liquid at rest, with the $z$-axis pointing upwards. We identify a relatively open flat portion $\Sigma\subset\p\Omega\cap\{z=0\}$ with an open subset of $\R^2$. The lid covers $\Sigma$ except for a nonempty connected open set $F\Subset\Sigma$. Writing
\[
 K=\Sigma\setminus F,\qquad \Gamma=\p F,\qquad W=\p\Omega\setminus\Sigma,
\]
we refer to $F$ as the equilibrium free surface, $K$ as the lower face of the lid, $\Gamma$ as the edge of the opening, and $W$ as the wetted walls and bottom of the container (Figure~\ref{fig:tank}).

In the classical linear theory of irrotational water waves without surface tension (see, for instance, Lamb \cite{Lamb} and Abramson \cite{Abramson}), small oscillations about rest are governed on the fixed equilibrium domain $\Omega$ by a velocity potential $\Phi(X,t)$ and free-surface elevation $\zeta(s,t)$; linearizing the free-boundary conditions onto $F$ at $z=0$ gives the kinematic condition $\zeta_t=\p_z\Phi$ (the surface moves with the liquid) and the dynamic condition $\Phi_t+g\zeta=0$ (constant atmospheric pressure via Bernoulli's law), where $g$ is the gravitational acceleration. For a standing wave $\Phi(X,t)=u(X)\cos\omega t$ of angular frequency $\omega>0$, eliminating $\zeta$ yields the mixed Steklov--Neumann eigenvalue problem
\begin{equation}\label{model}
 \begin{cases}
 \Delta u=0 &\text{in }\Omega,\\
 \p_\nu u=0 &\text{on }W\cup K,\\
 \p_z u=\la u &\text{on }F,
 \end{cases}
\end{equation}
where $\nu$ is the unit outward normal to $\p\Omega$ and $\la=\omega^2/g$. The top trace $f(s):=u(s,0)$ has a direct physical interpretation on both sides of $\Gamma$. On the opening $F$, the free-surface elevation is $\zeta(s,t)=(\omega/g)f(s)\sin\omega t$, whereas under the lid $K$, where vertical motion is blocked, the linearized Bernoulli law gives the dynamic pressure $p_{\mathrm{dyn}}(s,0,t)=-\rho\,\p_t\Phi(s,0,t)=\rho\omega f(s)\sin\omega t$ (measured relative to atmospheric pressure) for a liquid of constant density $\rho$.

As usual, we understand \eqref{model} in the weak sense. A non-trivial function $u\in H^1(\Omega)$ and $\la\in\R$ form an eigenpair if
\begin{equation}\label{weak}
 \int_\Omega Du\cdot D\varphi\dd X=\la\int_F f\varphi\dd s,\qquad
 \forall\,\varphi\in H^1(\Omega).
\end{equation}
By standard spectral theory for compact operators, the eigenvalues of \eqref{weak}, counted with multiplicity, form a sequence
\[
 0=\la_0<\la_1\le\la_2\le\cdots\longrightarrow\infty,
\]
with $\la_0=0$ corresponding to constant functions. Throughout the paper, a \emph{mode} refers to a real-valued eigenfunction with $\la>0$, and a \emph{fundamental mode} to one associated with $\la_1$. Taking $\varphi=1$ in \eqref{weak} gives $\int_F f\dd s=0$, which reflects conservation of volume.

\medskip

Consider first a classical uncovered vertical cylinder $\Omega=D\times(-H,0)$ (so $F=\Sigma=D$ and $K=\emptyset$) over a bounded, smooth, simply connected cross-section $D\subset\R^2$. Separating variables via $u(s,z)=f(s)\cosh\big(k(z+H)\big)/\cosh(kH)$ with $k>0$ reduces \eqref{model} to the planar Neumann eigenvalue problem (see \cite[Art.~257]{Lamb})
\[
 -\Delta_s f=k^2 f\quad\text{in }D,\qquad
 \p_\nu f=0\quad\text{on }\p D,\qquad
 \la=k\tanh(kH).
\]
Since $k\mapsto k\tanh(kH)$ is strictly increasing on $(0,\infty)$, the fundamental sloshing eigenvalue $\la_1$ corresponds to the first positive Neumann eigenvalue $k_1^2$ of $D$, and the free-surface trace $f$ of any fundamental mode is a first nonconstant Neumann eigenfunction on $D$. In particular, locating the points of maximum wave amplitude reduces to Rauch's \emph{hot spots} conjecture \cite{High,Rauch}, recently proved for such domains \cite{DJYZ,OAI} following earlier work on special classes of domains (see, e.g., \cite{CGY} and the references therein). Thus $f$ attains its global maximum and minimum only on the container wall $\p D$, whereas interior extrema can occur when $D$ has holes \cite{Burdzy}. Likewise, because $k_1^2$ lies strictly below the first Dirichlet eigenvalue of $D$ \cite{Polya}, domain monotonicity and Courant's nodal domain theorem rule out both interior nodal domains \cite{Pleijel} and boundary zeros of higher multiplicity. Hence the nodal line $\{f=0\}$ is a simple smooth arc meeting $\p D$ at two regular points, where the wall condition $\p_\nu f=0$ forces $D_s f$ to be tangential to $\p D$ and the nodal line to meet the wall \emph{orthogonally}.

Our goal is to understand how placing a horizontal rigid lid on the container alters both boundary behaviors. Across the lid edge $\Gamma$, the liquid is free to move horizontally beneath $K$ while the vertical boundary condition jumps from $\p_z u=\la u$ on $F$ to $\p_z u=0$ on $K$. As we show below, this discontinuity produces a logarithmic singularity along $\Gamma$ that simultaneously repels the points of greatest elevation into the interior of $F$ and bends obliquely intersecting nodal lines with infinite curvature.

\subsection{High spots}
During one half-period of a mode, the free surface achieves its greatest elevation at the maximum points of $f$ on $\overline F$, and during the next half-period at the minimum points of $f$. Following Kulczycki and Kuznetsov \cite{High,Trough}, who initiated the systematic study of these extrema for fundamental sloshing modes, we call them \emph{high spots}. Our first theorem establishes a uniform relative drop in wave amplitude near $\p F$, pushing the high spots of \emph{every} mode strictly into the opening.

\begin{theorem}\label{thm:high}
Assume that $F\Subset\Sigma$ has Lipschitz boundary. There exist constants $c_0,c_1\in(0,1)$, depending only on $\Omega$ and $F$, such that for every mode $u$ of \eqref{model} with eigenvalue $\la>0$, its trace $f=u(\cdot,0)$ belongs to $C(\Sigma)$ and satisfies
\begin{equation}\label{gap}
 \pm f(s)\le (1-c_1)\max_{\overline F}(\pm f)
 \qquad\text{for all }s\in\overline F\text{ with }\dist(s,\p F)\le\frac{c_0}{\la}.
\end{equation}
In particular, every maximum or minimum point of $f$ on $\overline F$ lies in $F$ at distance at least $c_0/\la$ from $\p F$.
\end{theorem}

\begin{figure}[htbp]
\centering
\begin{tikzpicture}[x=1cm,y=1cm,>=Stealth,font=\small,line cap=round,line join=round]
 \begin{scope}
  \node at (0,2.10) {Uncovered cylinder};
  \filldraw[fill=water!7,thick] (0,0) circle(1.36);
  \draw[slate,densely dashed] (0,-1.36)--(0,1.36);
  \fill[point] (-1.36,0) circle(2.1pt) (1.36,0) circle(2.1pt);
  \node at (-.65,.48) {$-$}; \node at (.65,.48) {$+$};
  \node[water] at (.58,-.56) {$F$};
  \fill[water!7] (-1.36,-2.18) rectangle (1.36,-3.10);
  \draw[thick] (-1.36,-2.02)--(-1.36,-3.10)--(1.36,-3.10)--(1.36,-2.02);
  \draw[water,very thick] (-1.36,-2.18)--(1.36,-2.18);
  \node at (0,-2.64) {$\Omega$};
 \end{scope}
 \begin{scope}[shift={(6.8,0)}]
  \node at (0,2.10) {Cylinder with an annular lid};
  \filldraw[draw=slate,thick,fill=slate!21] (0,0) circle(1.86);
  \filldraw[draw=black,thick,fill=water!22] (0,0) circle(1.36);
  \filldraw[draw=water,fill=water!6,densely dashed] (0,0) circle(0.94);
  \node[water] at (0,0) {$F$};
  \node at (-1.59,0) {$K$};
  \draw[<->,thin] (0.95,0)--(1.35,0);
  \draw[thin] (1.15,.06)--(1.98,.64)--(2.22,.64);
  \node[right,inner sep=1.5pt] at (2.24,.64) {$c_0/\la$};
  \draw[slate] (-.96,.96)--(-1.92,1.38)--(-2.10,1.38);
  \node[left,inner sep=1.5pt] at (-2.12,1.38) {$\Gamma$};
  \fill[water!7] (-1.86,-2.18) rectangle (1.86,-3.10);
  \filldraw[fill=slate!21] (-1.86,-2.18) rectangle (-1.36,-2.03);
  \filldraw[fill=slate!21] (1.36,-2.18) rectangle (1.86,-2.03);
  \draw[thick] (-1.86,-2.02)--(-1.86,-3.10)--(1.86,-3.10)--(1.86,-2.02);
  \draw[water,very thick] (-1.36,-2.18)--(1.36,-2.18);
  \node at (0,-2.64) {$\Omega$};
 \end{scope}
\end{tikzpicture}
\caption{High spots (dots) without a lid and the $c_0/\la$-collar under an annular lid.}
\label{fig:cylinders}
\end{figure}
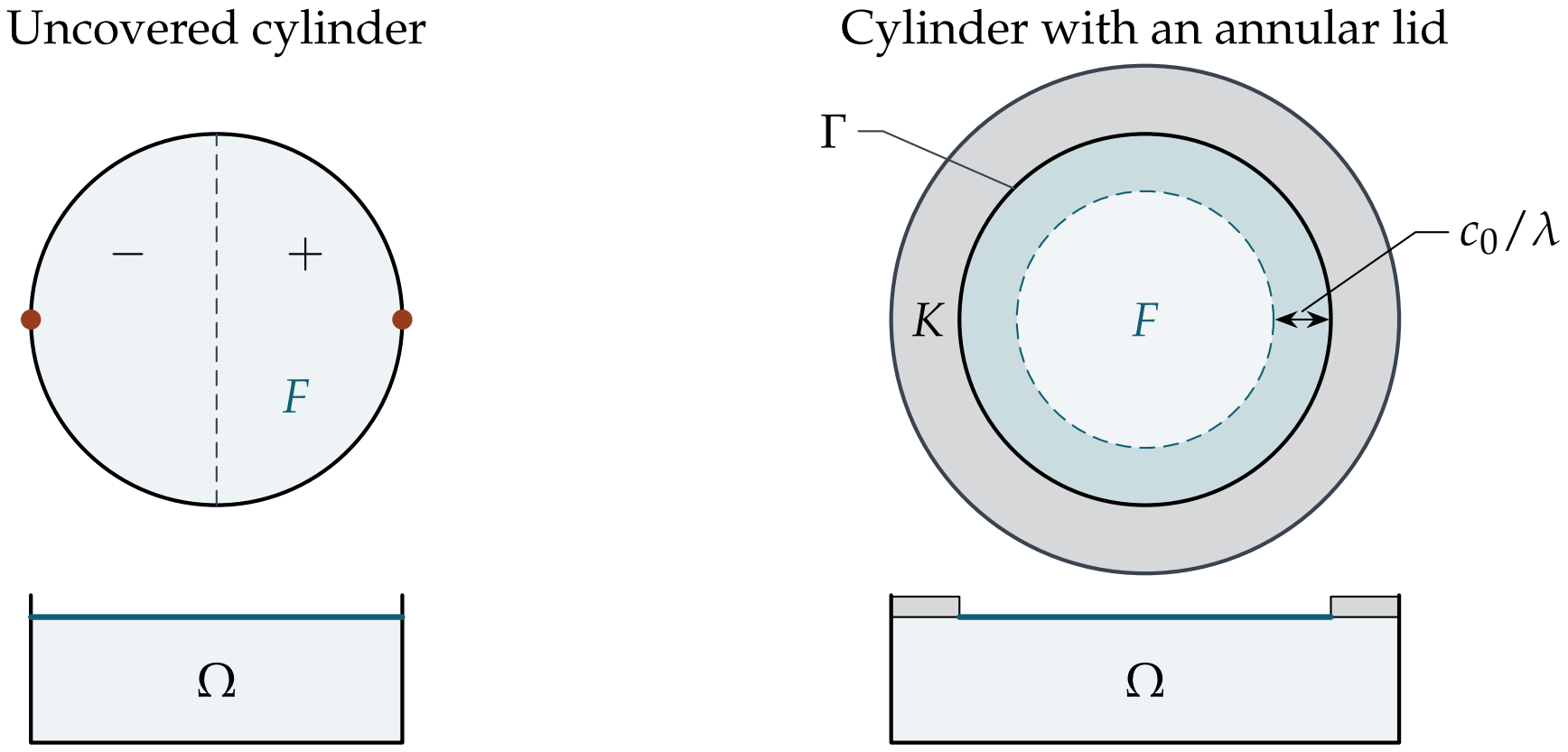

Free-surface amplitude profiles in a circular cylinder have been studied since Guthrie's experiments \cite{Guthrie} and Rayleigh's Bessel-function analysis \cite{Rayleigh}. For a fundamental mode of the uncovered unit circular cylinder $B'_1\times(-H,0)$, the trace is $f(r,\theta)=J_1(\alpha r)\cos\theta$, where $J_1$ is the Bessel function of the first kind of order $1$ and $\alpha$ is the first positive zero of $J_1'$. Its high spots lie at two antipodal points on $\p B'_1$, as shown in Figure~\ref{fig:cylinders} (left).

By contrast, if the same circular opening $F=B'_1$ lies inside a wider tank $B'_R\times(-H,0)$, $R>1$, covered on $1\le\abs{s}<R$ by a rigid annular lid (a common anti-slosh baffle configuration in propellant tanks \cite{BE}), Theorem~\ref{thm:high} pushes the high spots of every mode strictly into the open disk (Figure~\ref{fig:cylinders}, right). In the half-space limit $R,H\to\infty$, known as the \emph{ice-fishing problem} \cite{KK,KKfull,Troesch}, Kozlov and Kuznetsov \cite[Lemma~1]{KK} showed that the radial profile $v(r)$ of the fundamental trace $v(r)\cos\theta$, normalized by $v(1)=1$, satisfies
\[
 v(r)=1+\frac{\la_1}{\pi}(r-1)\log\abs{r-1}+O(\abs{r-1})\qquad\text{as }r\uparrow1,
\]
which implies $v(r)>v(1)$ near $r=1$ and places the high spots of the fundamental mode inside the disk \cite[Theorem~3.2]{High}. It is worth emphasizing that Theorem~\ref{thm:high} applies to \emph{every} mode, without requiring cylindrical geometry, symmetry, regularity of $\Gamma$ beyond Lipschitz, or simple connectivity of $F$.

\subsection{Edge asymptotics}
Both the repulsion of high spots in Theorem~\ref{thm:high} and the bending of nodal lines across $\Gamma$ stem from the local behavior of $u$ along the lid edge. To make this precise, we examine the asymptotic behavior of $u$ near an arbitrary point of $\Gamma$. Along the flat portion $\Sigma$ of the boundary, the boundary condition in \eqref{model} can be written as the Robin condition
\[
 \p_z u=\la\one_F u\qquad\text{on }\Sigma
\]
with a discontinuous coefficient. Unlike the classical mixed Dirichlet--Neumann (Zaremba) problem \cite{Grisvard}, where solutions typically exhibit $r^{1/2}$ singularities at the interface (see \cite{CDL} for optimal regularity of solutions, and \cite{CD} for singular perturbations from Neumann--Robin to Dirichlet--Neumann problems), here only the zeroth-order coefficient jumps across $\Gamma$.

At a smooth point $P\in\Gamma$ where $f(P)\ne0$, the normal derivative $\p_z u$ jumps by $\la f(P)$ across $\Gamma$, giving rise to a logarithmic singularity in the gradient analogous to that of the velocity at a plate edge in the two-dimensional dock problem \cite{FL,Porter}. The underlying mechanism is already visible in the two-dimensional lower half-plane $\{(x,z):z<0\}$ with polar coordinates $x=r\cos\theta$, $z=r\sin\theta$, $\theta\in(-\pi,0)$: taking the principal branch of $\log$, the harmonic function
\[
 w(x,z)=1-\frac{\la}{\pi}\operatorname{Re}\big((x+iz)\log(-x-iz)\big)=1+\frac{\la}{\pi}\big(x\log(1/r)+z(\theta+\pi)\big)
\]
has normal derivative $\p_z w=\la(\theta+\pi)/\pi$, which jumps from $0$ on $\{x<0,z=0\}$ to $\la$ on $\{x>0,z=0\}$, while its tangential derivative $\p_x w=\frac{\la}{\pi}(\log(1/r)-1)$ diverges logarithmically at the origin. What happens if $f(P)=0$, for instance where a nodal line meets $\Gamma$? In this case $\la\one_F f$ tends to zero from both sides of $\Gamma$, and one might wonder whether the logarithmic singularity disappears. Our next theorem shows that if $u$ vanishes to order $m$ at $P$, then the leading homogeneous harmonic polynomial of degree $m$ (which only sees the homogeneous Neumann condition) is always followed by a \emph{nonzero} logarithmic term of degree $m+1$.

\medskip

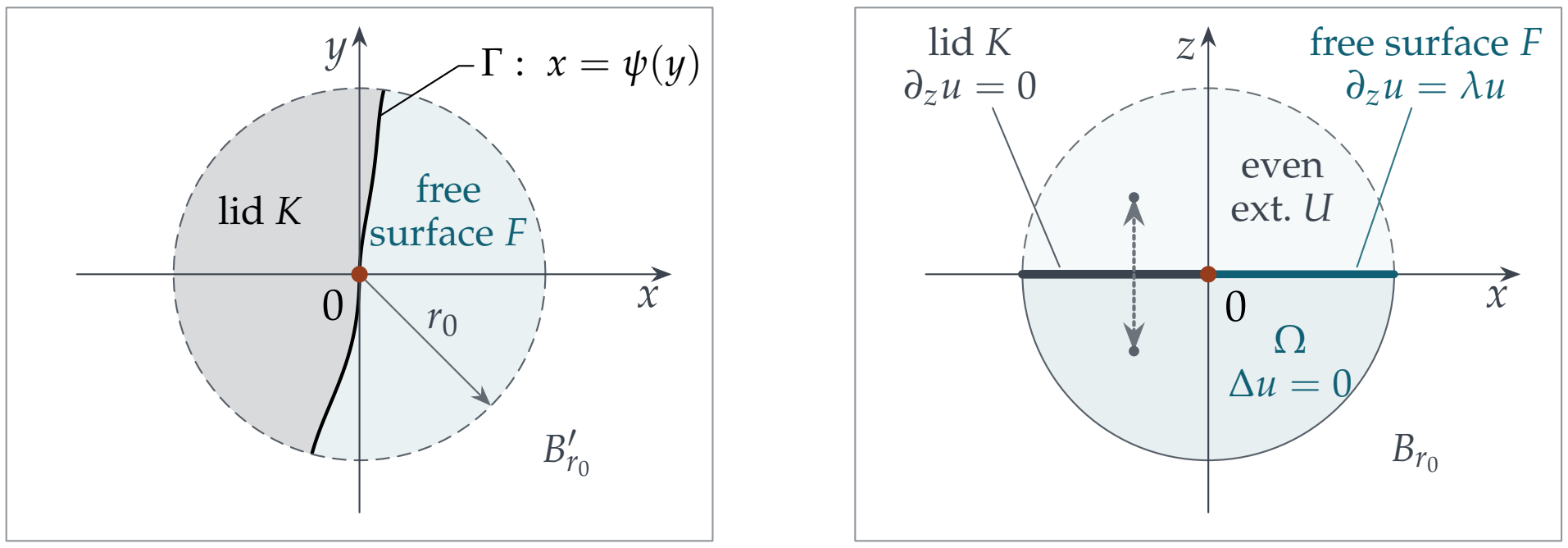
\begin{figure}[htbp]
\centering
\begin{tikzpicture}[x=1cm,y=1cm,>=Stealth,line cap=round,line join=round,font=\small]
 \begin{scope}
  \begin{scope}
   \clip (-2.85,-2.15) rectangle (2.85,2.15);
   \begin{scope}
    \clip (0,0) circle (1.50);
    \fill[water!9] (-1.60,-1.60) rectangle (1.60,1.60);
    \path[fill=slate!20]
      (-1.60,-1.58) --
      plot[domain=-1.58:1.58,samples=120]
        ({0.16*\x*pow(abs(\x),0.7) + 0.06*pow(abs(\x),1.7)*cos(deg(2.4*\x - 0.4))},{\x})
      -- (-1.60,1.58) -- cycle;
    \draw[thick]
      plot[domain=-1.58:1.58,samples=120]
        ({0.16*\x*pow(abs(\x),0.7) + 0.06*pow(abs(\x),1.7)*cos(deg(2.4*\x - 0.4))},{\x});
   \end{scope}
   \draw[slate!85,densely dashed] (0,0) circle (1.50);
   \draw[->,slate] (-2.28,0)--(2.52,0) node[below left,inner sep=2.5pt] {$x$};
   \draw[->,slate] (0,-1.92)--(0,2.00) node[below left,inner sep=2.5pt] {$y$};
   \draw[->,slate!80,thin] (0,0)--(1.061,-1.061);
   \node[slate,font=\footnotesize,above right,inner sep=1pt] at (0.50,-0.54) {$r_0$};
   \fill[point] (0,0) circle(1.9pt);
   \node[below left,inner sep=2.5pt] at (-0.03,-0.03) {$0$};
   \node[font=\footnotesize] at (-0.80,0.52) {lid $K$};
   \node[water,font=\footnotesize,align=center] at (0.72,0.52) {free\\[-1pt]surface $F$};
   \node[slate,font=\footnotesize] at (1.68,-1.44) {$B'_{r_0}$};
   \draw[thin] (0.17,1.28)--(0.80,1.68)--(0.92,1.68);
   \node[right,font=\footnotesize,inner sep=1.5pt] at (0.92,1.68) {$\Gamma:\ x=\psi(y)$};
  \end{scope}
  \draw[slate!55,thin] (-2.85,-2.15) rectangle (2.85,2.15);
  \node[below=5pt] at (0,-2.15) {(a) Horizontal disk $B'_{r_0}\subset\{z=0\}$};
 \end{scope}

 \begin{scope}[shift={(6.85,0)}]
  \begin{scope}
   \clip (-2.85,-2.15) rectangle (2.85,2.15);
   \path[fill=water!4] (-1.50,0) arc[start angle=180,end angle=0,radius=1.50] -- cycle;
   \path[fill=water!10] (-1.50,0) arc[start angle=180,end angle=360,radius=1.50] -- cycle;
   \draw[slate!75,densely dashed] (1.50,0) arc[start angle=0,end angle=180,radius=1.50];
   \draw[slate!85] (-1.50,0) arc[start angle=180,end angle=360,radius=1.50];
   \draw[->,slate] (-2.28,0)--(2.52,0) node[below left,inner sep=2.5pt] {$x$};
   \draw[->,slate] (0,-1.92)--(0,2.00) node[below left,inner sep=2.5pt] {$z$};
   \draw[slate,line width=2.0pt] (-1.50,0)--(0,0);
   \draw[water,line width=1.8pt] (0,0)--(1.50,0);
   \fill[point] (0,0) circle(1.9pt);
   \node[below right,inner sep=2.5pt] at (0.04,-0.04) {$0$};
   \draw[<->,slate!75,densely dotted,thick] (-0.60,-0.62)--(-0.60,0.62);
   \fill[slate!85] (-0.60,-0.62) circle(1.2pt) (-0.60,0.62) circle(1.2pt);
   \draw[slate!85,thin] (-1.20,0.06)--(-1.74,1.34);
   \node[slate,font=\footnotesize,align=center] at (-1.92,1.68)
     {lid $K$\\[-1pt]$\p_z u=0$};
   \draw[water!85,thin] (1.20,0.06)--(1.64,1.34);
   \node[water,font=\footnotesize,align=center] at (1.76,1.68)
     {free surface $F$\\[-1pt]$\p_z u=\la u$};
   \node[slate,font=\footnotesize,align=center] at (0.60,0.68)
     {even\\[-1pt]ext.\ $U$};
   \node[water,font=\footnotesize,align=center] at (0.66,-0.70)
     {$\Omega$\\[-1pt]$\Delta u=0$};
   \node[slate,font=\footnotesize] at (1.68,-1.44) {$B_{r_0}$};
  \end{scope}
  \draw[slate!55,thin] (-2.85,-2.15) rectangle (2.85,2.15);
  \node[below=5pt] at (0,-2.15) {(b) Vertical slice $\{y=0\}$ and reflection $U$};
 \end{scope}
\end{tikzpicture}
\caption{Local setup at $0\in\Gamma$ in Theorem~\ref{thm:edge}.}
\label{fig:dini}
\end{figure}

Fix a point of $\Gamma$, which after a translation we take to be the origin $0$. Write $r=\abs{X}$, denote by $B'_r=B_r\cap\{z=0\}$ the horizontal disk of radius $r$ centered at $0$, and let $U(s,z)=u(s,-\abs{z})$ be the local even extension of $u$ across $\{z=0\}$. Assume that $\p F$ satisfies a Dini condition at $0$: in suitable orthonormal coordinates $s=(x,y)$ centered at $0$, there exist $r_0>0$, a continuous function $\psi:[-r_0,r_0]\to\R$, and a nondecreasing modulus $\omega_0:[0,r_0]\to[0,\infty)$ such that
\begin{equation}\label{dini}
 F\cap B'_{r_0}=\{x>\psi(y)\}\cap B'_{r_0},\qquad
 \abs{\psi(y)}\le\abs{y}\,\omega_0(\abs{y}),\qquad
 \int_0^{r_0}\omega_0(\rho)\frac{\dd\rho}{\rho}<\infty.
\end{equation}
In particular, the $y$-axis is tangent to $\Gamma$ at $0$ and the positive $x$-axis points along the inward normal to $F$ at $0$ (Figure~\ref{fig:dini}). Note that \eqref{dini} holds at every point of $\Gamma$ whenever $F$ has $C^{1,\mathrm{Dini}}$ boundary.

\begin{theorem}\label{thm:edge}
Suppose that $F$ satisfies \eqref{dini} at $0\in\Gamma$, and let $u$ be a mode of \eqref{model}. Then there exist a unique integer $m\ge0$ and unique nonzero homogeneous harmonic polynomials $P_m$ and $Q_{m+1}$, of degrees $m$ and $m+1$ and even in $z$, such that as $X\to0$,
\begin{equation}\label{edge}
 U(X)=P_m(X)+Q_{m+1}(X)\log(1/r)+O(r^{m+1}).
\end{equation}
\end{theorem}

Here, $Q_{m+1}$ is determined explicitly from $P_m$ by \eqref{moment}. In particular, when $m=0$ (i.e., $f(0)\ne0$), we have $P_0(X)=f(0)$ and $Q_1(X)=(\la/\pi)f(0)x$. Along the inward normal, \eqref{edge} therefore reads
\begin{equation}\label{climb}
 f(x,0)=f(0)+\frac{\la}{\pi}f(0)\,x\log(1/x)+O(x)\qquad\text{as }x\downarrow0.
\end{equation}
This generalizes the radial expansion of Kozlov and Kuznetsov \cite{KK} and exhibits the local mechanism behind the repulsion of high spots: since the logarithmic term dominates $O(x)$ as $x\downarrow0$, we have $\abs{f(x,0)}>\abs{f(0)}$ for small $x>0$, so $f$ cannot attain a positive maximum or a negative minimum at $0$. Theorem~\ref{thm:high} strengthens this local obstruction into a quantitative, mode-independent repulsion under a mere Lipschitz assumption on $\p F$.

\Needspace{9\baselineskip}
\subsection{Bending of nodal lines}
As an application of Theorem~\ref{thm:edge}, we study how a free-surface nodal line meets and crosses the edge of the opening. In the coordinates $s=(x,y)$ of \eqref{dini}, whenever $f(0)=0$, Theorem~\ref{thm:edge} gives $m\ge1$, so $f$ is differentiable at $0$ in $\Sigma$ and satisfies $f(\psi(y),y)=f_y(0)y+o(\abs{y})$ along $\Gamma$ as $y\to0$. We say that $0$ is a \emph{simple zero} of $f|_\Gamma$ if $f(0)=0$ and $b:=f_y(0)\ne0$. In this case we necessarily have $m=1$ and
\[
 P_1(X)=ax+by,\qquad a=f_x(0),\quad b=f_y(0)\ne0,
\]
while \eqref{moment} gives
\[
 Q_2(X)=\frac{\la}{2\pi}\big(a(x^2-z^2)+2bxy\big).
\]
Whereas $P_1$ determines the tangent line to the zero set at $0$, the appearance of the logarithmic term $Q_2\log(1/r)$ forces a singular bending in curvature across $\Gamma$, unless the crossing is orthogonal.

\Needspace{10\baselineskip}
\begin{theorem}\label{thm:bend}
Let $u$ be a mode of \eqref{model} and suppose that $F$ satisfies \eqref{dini} at $0\in\Gamma$. Assume that $0$ is a simple zero of $f|_\Gamma$ and set $\sigma=-f_x(0)/f_y(0)$ in the coordinates $s=(x,y)$ of \eqref{dini}. Near $0$, the zero set of $f$ in $\Sigma$ is a single $C^1$ curve $y=y(x)$, smooth for $x\ne0$, satisfying
\begin{equation}\label{bend}
 y(x)=\sigma x-\frac{\la\sigma}{2\pi}x^2\log(1/\abs{x})+h(x),
 \qquad h\in C^2,\quad h(0)=h'(0)=0.
\end{equation}
In particular, the curve is $C^2$ across $\Gamma$ if and only if it meets $\Gamma$ orthogonally.
\end{theorem}

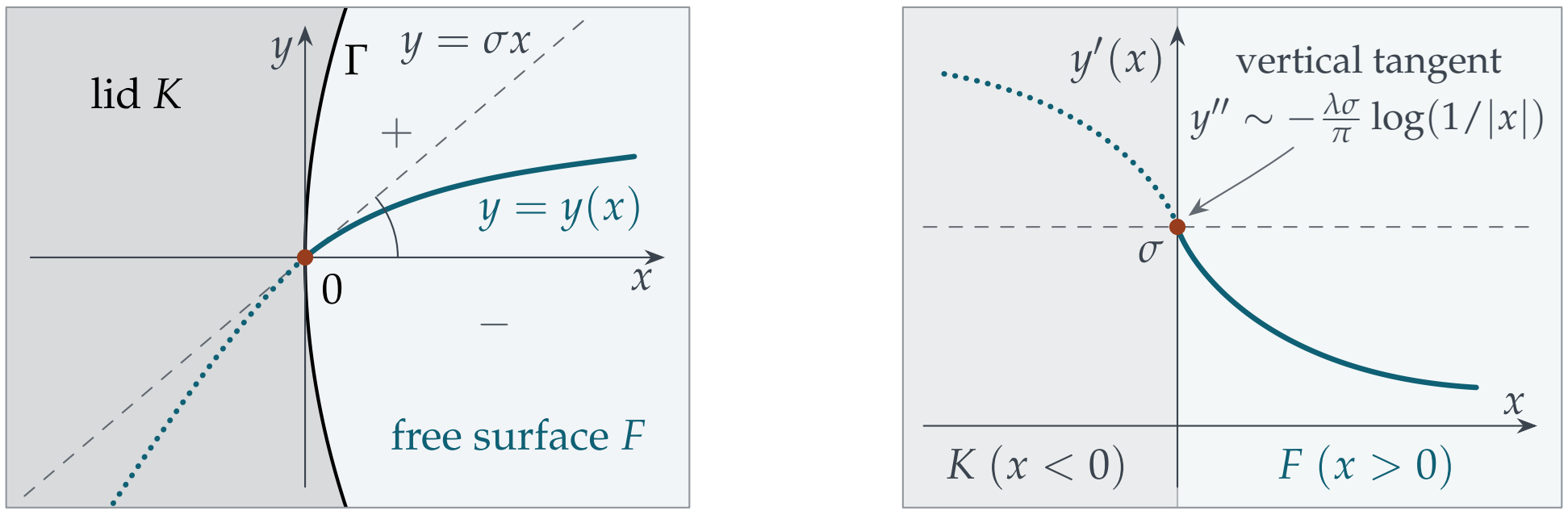
\begin{figure}[htbp]
\centering
\begin{tikzpicture}[x=1cm,y=1cm,>=Stealth,line cap=round,line join=round,font=\small]
 \begin{scope}
  \begin{scope}
   \clip (-2.45,-2.05) rectangle (3.15,2.05);
   \fill[water!6] (-2.45,-2.05) rectangle (3.15,2.05);
   \path[fill=slate!20]
     (-2.45,-2.15) -- (0.37,-2.15)
     -- plot[domain=-2.15:2.15,samples=60] ({0.08*\x*\x},{\x})
     -- (-2.45,2.15) -- cycle;
   \draw[thick] plot[domain=-2.15:2.15,samples=60] ({0.08*\x*\x},{\x});
   \draw[->,slate] (-2.25,0)--(2.95,0) node[below left,inner sep=2.5pt] {$x$};
   \draw[->,slate] (0,-1.88)--(0,1.90) node[below left,inner sep=2.5pt] {$y$};
   \draw[slate!80,dashed] (-2.30,-1.955)--(2.30,1.955);
   \draw[water,line width=1.25pt]
     (0,0) -- plot[domain=0.004:2.70,samples=110]
       ({\x},{0.85*\x - 0.135*\x*\x*ln(12/\x)});
   \draw[water,dash pattern=on .1pt off 2.5pt,line width=1.28pt]
     (0,0) -- plot[domain=0.004:1.75,samples=85]
       ({-\x},{-0.85*\x - 0.135*\x*\x*ln(12/\x)});
   \draw[slate,thin] (0.76,0) arc[start angle=0,end angle=40.36,radius=0.76];
   \fill[point] (0,0) circle(1.9pt);
   \node[below right,inner sep=2.5pt] at (0.04,-0.04) {$0$};
   \node at (-1.38,1.35) {lid $K$};
   \node[water] at (1.75,-1.45) {free surface $F$};
   \node[right,inner sep=2pt] at (0.24,1.62) {$\Gamma$};
   \node[slate,above left,inner sep=1.5pt] at (1.92,1.52) {$y=\sigma x$};
   \node[water,below,inner sep=2.5pt] at (2.10,0.68) {$y=y(x)$};
   \node[slate!85] at (0.75,1.02) {$+$};
   \node[slate!85] at (1.55,-0.55) {$-$};
  \end{scope}
  \draw[slate!55,thin] (-2.45,-2.05) rectangle (3.15,2.05);
  \node[below=5pt] at (0.35,-2.05) {(a) Oblique crossing ($\sigma>0$) near $0\in\Gamma$};
 \end{scope}

 \begin{scope}[shift={(7.15,0)}]
  \begin{scope}
   \clip (-2.25,-2.05) rectangle (3.15,2.05);
   \fill[slate!10] (-2.25,-2.05) rectangle (0,2.05);
   \fill[water!5] (0,-2.05) rectangle (3.15,2.05);
   \draw[slate!40,thin] (0,-2.05)--(0,2.05);
   \draw[->,slate] (-2.08,-1.38)--(2.95,-1.38) node[above left,inner sep=2.5pt] {$x$};
   \draw[->,slate] (0,-1.88)--(0,1.90) node[below left,inner sep=2.5pt] {$y'(x)$};
   \draw[slate!75,dashed] (-2.08,0.25)--(2.90,0.25);
   \node[slate,below left,inner sep=2.5pt] at (-0.02,0.23) {$\sigma$};
   \draw[water,dash pattern=on .1pt off 2.5pt,line width=1.28pt]
     plot[domain=0.001:1.95,samples=120]
       ({-\x},{0.25 + 0.48*\x*ln(7.5/\x)});
   \draw[water,line width=1.25pt]
     plot[domain=0.001:2.45,samples=130]
       ({\x},{0.25 - 0.48*\x*ln(7.5/\x)});
   \fill[point] (0,0.25) circle(1.9pt);
   \node[slate,font=\footnotesize,align=center] at (1.57,1.34)
     {vertical tangent\\[1pt] $y''\sim -\tfrac{\la\sigma}{\pi}\log(1/\abs{x})$};
   \draw[->,slate!80,thin] (0.95,0.90) .. controls (0.62,0.66) and (0.28,0.48) .. (0.09,0.34);
   \node[slate] at (-1.15,-1.72) {$K\ (x<0)$};
   \node[water] at (1.55,-1.72) {$F\ (x>0)$};
  \end{scope}
  \draw[slate!55,thin] (-2.25,-2.05) rectangle (3.15,2.05);
  \node[below=5pt] at (0.45,-2.05) {(b) Tangent slope $y'(x)$ across $\Gamma$};
 \end{scope}
\end{tikzpicture}
\caption{An oblique crossing in Theorem~\ref{thm:bend}, with $\sigma>0$ and $b>0$.}
\label{fig:bend}
\end{figure}

Theorem~\ref{thm:bend} shows that a free-surface nodal line does not terminate at $\Gamma$, but continues across the edge as a $C^1$ line of zero pressure oscillation beneath the lid. This admits a direct physical interpretation in terms of the horizontal fluid velocity $D_s\Phi(s,0,t)=D_s f(s)\cos\omega t$. Because the nodal curve $\{f=0\}$ is a level set of $f$, the horizontal flow crosses it orthogonally at every regular point; in particular, at $0\in\Gamma$ the velocity $(a,b)\cos\omega t$ is perpendicular to the tangent line $ax+by=0$. At an impermeable vertical wall (for instance, in the uncovered cylinder discussed earlier), fluid cannot penetrate the boundary, so the velocity must be purely tangential ($a=f_x(0)=0$) and the nodal line is forced to meet the wall orthogonally. Beneath a horizontal rigid lid, by contrast,  liquid is allowed to slosh horizontally in and out across $\Gamma$. Whenever there is a nonzero horizontal flow across the lid edge at $0$ ($a=f_x(0)\ne0$), the velocity vector tilts away from $\Gamma$ and, with $b=f_y(0)\ne0$ and $y'(0)=-a/b=\sigma$, the nodal line tilts away from the normal by the same angle---making the crossing \emph{oblique} precisely when fluid exchanges horizontally across the rim.

The jump in the Robin coefficient across $\Gamma$ enters at the next order through the restriction of $Q_2$ to the tangent line $y=\sigma x$. Since $P_1(s,0)=b(y-\sigma x)$ (so $a=-b\sigma$), we have
\[
 Q_2(x,\sigma x,0)=\frac{\la}{2\pi}(a+2b\sigma)x^2
 =\frac{\la b\sigma}{2\pi}x^2.
\]
For an orthogonal crossing ($\sigma=0$), this quantity vanishes even though $Q_2(X)=(\la b/\pi)xy$ is nonzero, and Theorem~\ref{thm:bend} implies that the free-surface nodal arc and the sub-lid zero-pressure arc meet with the same finite limiting curvature at $\Gamma$; a simple example is the nodal diameter of $v(r)\cos\theta$ in the circular ice-fishing problem discussed above. When $\sigma\ne0$, on the other hand, differentiating \eqref{bend} for $x\ne0$ yields
\[
 y'(x)=\sigma-\frac{\la\sigma}{\pi}x\log(1/\abs{x})+O(\abs{x}),\qquad
 y''(x)=-\frac{\la\sigma}{\pi}\log(1/\abs{x})+O(1)\qquad\text{as }x\to0.
\]
Thus $\abs{y'(x)}<\abs{\sigma}$ for small $x>0$, meaning that the nodal line bends towards the inward normal upon entering $F$ (Figure~\ref{fig:bend}). Moreover, $y''(x)$ keeps the same sign on both sides of $\Gamma$, so the curve remains on one side of its tangent line $y=\sigma x$, while its curvature
\[
 \kappa(x)=\frac{\abs{y''(x)}}{(1+y'(x)^2)^{3/2}}
 =\frac{\la\abs{\sigma}}{\pi(1+\sigma^2)^{3/2}}\log(1/\abs{x})+O(1)\qquad\text{as }x\to0
\]
diverges logarithmically from both sides; notice that the local geometry of $\Gamma$ beyond its tangent line at $0$ enters only the $O(1)$ term. In terms of the crossing angle $\theta=\arctan\sigma\in(-\pi/2,\pi/2)$ with the inward normal, the leading coefficient equals $(\la/\pi)\abs{\sin\theta}\cos^2\theta$, which scales linearly with $\la$ and peaks at $\abs{\sigma}=1/\sqrt{2}$ ($\abs{\theta}\approx35.3^\circ$).

\subsection{Ideas of the proofs}
Let us briefly sketch the main ideas behind our proofs, beginning with Theorem~\ref{thm:edge}. When one zooms in at $0\in\Gamma$, the right-hand side of $\p_z u=\la\one_F u$ scales away, so to leading order $u$ sees a homogeneous Neumann condition across the entire flat top and does not feel the lid edge. Expanding the single-layer potential of $\la\one_F f$ and invoking strong unique continuation for rough Robin potentials \cite{LiR} extracts the nonzero leading polynomial $P_m$ without any regularity assumption on $\p F$. The next-order logarithmic term sees the jump in the Robin coefficient across $\Gamma$. Using the Dini condition \eqref{dini}, we replace $F$ by its tangent half-plane $\{x>0\}$; the critical homogeneity of the kernel then produces the $\log(1/r)$ term, whose coefficient $Q_{m+1}$ is shown to be nonzero by pairing it against a suitable harmonic polynomial on $\Ss^2$.

At a simple edge zero ($m=1$), $f$ is differentiable at $0$ itself, yet even when $\Gamma$ is smooth, \eqref{climb} prevents $f$ from being $C^1$ at nearby points of $\Gamma$ where $f\ne0$. Thus one cannot apply the implicit function theorem directly across $\Gamma$, and the pointwise $O(r^2)$ error in \eqref{edge} is too coarse to resolve curvature. To prove Theorem~\ref{thm:bend}, we refine the expansion of $U$ by subtracting an explicit model potential, isolating the logarithmic term and a single quadratic polynomial across $\Gamma$ up to an $o(r^2)$ error; rescaling and applying local boundary Schauder estimates away from $\Gamma$ then upgrades this approximation to $C^2$ convergence, yielding \eqref{bend}.

When $m=0$, \eqref{climb} rules out high spots on a $C^{1,\mathrm{Dini}}$ edge, but its error may depend on the mode and a Lipschitz edge need not admit a tangent line. To prove Theorem~\ref{thm:high}, we rescale the deficit $\max_{\overline F}(\pm f)\mp u$ at the natural scale $1/\la$ and combine uniform Harnack estimates with the single-layer representation to obtain a mode-independent inward logarithmic climb.

The rest of the paper is organized as follows. Section~\ref{sec:edge} develops the single-layer expansion and proves Theorem~\ref{thm:edge}. Section~\ref{sec:bend} establishes the refined second-order expansion at a simple zero and proves Theorem~\ref{thm:bend}. Finally, Section~\ref{sec:high} establishes the uniform local deficit bound and proves Theorem~\ref{thm:high}.

\section{Asymptotic expansion at the lid edge}\label{sec:edge}

\subsection{The single-layer potential}
Throughout the paper, we write $B_r^-=B_r\cap\{z<0\}$ and $B'_r=B_r\cap\{z=0\}$ for half-balls and horizontal disks centered at the origin, using $B_r^-(P)$ and $B'_r(P)$ when centered at another point $P\in\Sigma$. Fix $0\in\Sigma$ and choose $R>0$ small enough that $B_{2R}^-\subset\Omega$ and $B'_{2R}\subset\Sigma$. Letting $U(s,z)=u(s,-\abs{z})$ denote the even extension of $u$ across $\{z=0\}$ and setting $g=\la\one_F f$, we see from \eqref{weak} that
\[
 -\Delta U=2g\,\HH^2\lfloor_{\{z=0\}}\qquad\text{in }B_{2R}
\]
in the distributional sense. By the trace embedding $H^1(\Omega)\hookrightarrow L^4(\p\Omega)$, we have $f\in L^4(B'_{2R})$, so the Newtonian potential of $2g\one_{B'_R}\,\HH^2\lfloor_{\{z=0\}}$ is well defined on $\R^3$. Subtracting this potential and applying Weyl's lemma on $B_R$, we obtain the representation
\begin{equation}\label{layer}
 U(X)=H(X)+\frac{1}{2\pi}\int_{B'_R}\frac{g(t)}{\abs{X-(t,0)}}\dd t
 \qquad\text{in }B_R,
\end{equation}
where $H$ is harmonic in $B_R$ and even in $z$.

Moreover, denoting by $S$ the single-layer potential in \eqref{layer}, we have
\begin{equation}\label{layer-holder}
 \norm{S}_{C^{1/2}(B_R)}\le C_R\norm{g}_{L^4(B'_R)}.
\end{equation}
Indeed, the $L^\infty$ bound follows directly from H\"older's inequality. For $X_i=(s_i,z_i)\in B_R$, $i=1,2$, set $h=\abs{X_1-X_2}>0$ and $D=B'_{2h}(s_1)\cup B'_{2h}(s_2)$. Noting that $D\subset B'_{3h}(s_1)\cap B'_{3h}(s_2)$ while $\abs{Y-(t,0)}\ge\frac12\abs{s_1-t}$ along the segment joining $X_1$ and $X_2$ whenever $t\notin D$, we split the integral over $D$ and $B'_R\setminus D$ and apply H\"older's inequality to obtain
\[
\begin{aligned}
 \abs{S(X_1)-S(X_2)} &\le C\norm{g}_{L^4(B'_R)}
 \left[
 \left(\int_0^{3h}\rho^{-4/3}\rho\dd\rho\right)^{3/4}
 +h\left(\int_{2h}^\infty\rho^{-8/3}\rho\dd\rho\right)^{3/4}
 \right]\\
 &\le Ch^{1/2}\norm{g}_{L^4(B'_R)}.
\end{aligned}
\]
This proves \eqref{layer-holder}. Since $H$ is harmonic in $B_R$, we can further deduce that $U\in C^{1/2}_{\mathrm{loc}}(B_R)$ and hence $f\in C^{1/2}_{\mathrm{loc}}(\Sigma)$.

To expand the single-layer potential in \eqref{layer} near the origin, we first examine the kernel with its pole on the unit circle. Writing $t=\rho\zeta$ with $\rho=\abs{t}>0$ and $\zeta\in\Ss^1$, we have
\[
 \frac{1}{\abs{X-(t,0)}}=\frac{1}{\rho}\frac{1}{\abs{X/\rho-\zeta^0}},
 \qquad \zeta^0=(\zeta,0)\in\R^3.
\]

\begin{figure}[!htb]
\centering
\begin{tikzpicture}[x=1cm,y=1cm,>=Stealth,line cap=round,line join=round,font=\small]
  \coordinate (O) at (0,0);
  \coordinate (T) at (3.85,0);
  \coordinate (X) at (52:2.34);
  \filldraw[fill=water!7,thick] (O) ellipse (3.85 and 1.08);
  \draw[slate,densely dashed,thin,->] (O)--(0,2.35) node[above] {$z$};
  \node at (-1.88,0) {$z=0$};
  \node[below=2pt] at (0,-1.08) {$\mathbb S^1\times\{0\}$};
  \draw[slate,thick] (X)--node[pos=.28,above left=1pt] {$\abs{X}$} (O)
    --node[below=1pt] {$1$} (T);
  \draw[water,very thick] (X)--node[above right=1pt] {$\abs{X-\zeta^0}$} (T);
  \draw[slate,thin] (.55,0) arc (0:52:.55);
  \node at (26:.81) {$\theta$};
  \fill (O) circle(1.4pt) node[below left] {$0$};
  \fill[point] (X) circle(1.8pt) (T) circle(1.8pt);
  \node[above=2pt] at (X) {$X=(s,z)$};
  \node[right=2pt] at (T) {$\zeta^0=(\zeta,0)$};
\end{tikzpicture}
\caption{The pole $\zeta^0=(\zeta,0)$ and the angle $\theta$ between $X$ and $\zeta^0$.}
\label{fig:kernel}
\end{figure}
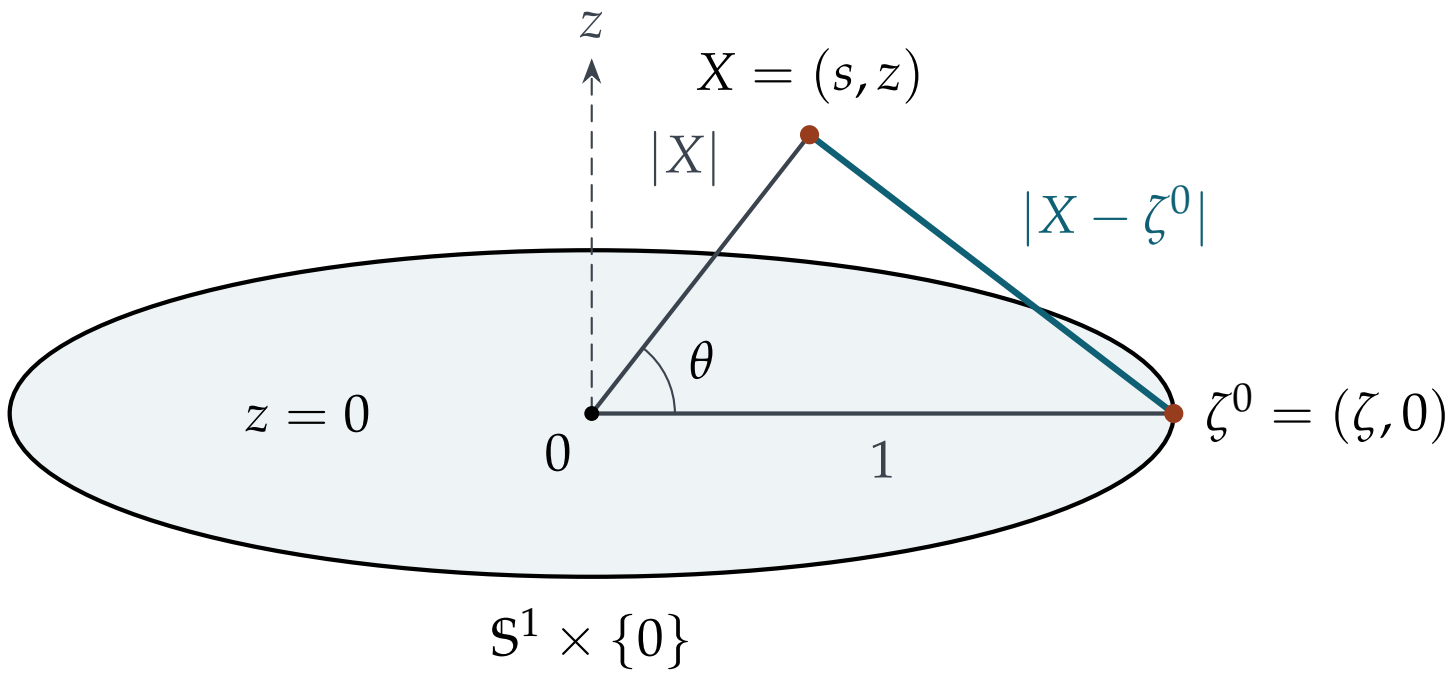

For fixed $\zeta\in\Ss^1$, let $Z_j(X,\zeta)$ denote the homogeneous polynomial of degree $j$ in the Taylor expansion of $\abs{X-\zeta^0}^{-1}$ at $X=0$. If $\theta$ is the angle between $X$ and $\zeta^0$ (Figure~\ref{fig:kernel}), the generating function for the Legendre polynomials gives
\[
 Z_j(X,\zeta)=\abs{X}^j L_j(\cos\theta),\qquad
 \cos\theta=\frac{X\cdot\zeta^0}{\abs{X}}\quad (X\ne0),
\]
where $L_j$ is normalized by $L_j(1)=1$; in particular, $\abs{Z_j(X,\zeta)}\le\abs{X}^j$. Because $X\mapsto\abs{X-\zeta^0}^{-1}$ is harmonic and even in $z$ for $\abs{X}<1$, each $Z_j(\cdot,\zeta)$ is an even homogeneous harmonic polynomial of degree $j$ (here and below, \emph{even} means even in $z$).

\begin{lemma}\label{lem:layer}
Let $U$ be given by \eqref{layer}, where $\abs{g(t)}\le C\abs{t}^k$ on $B'_R$ for some integer $k\ge0$. Then there exists an even harmonic polynomial $A$ of degree at most $k$ such that, uniformly for $\abs{X}\le r<R/4$,
\begin{equation}\label{annulus}
 U(X)=A(X)+\frac1{2\pi}\int_{2r<\abs{t}<R}
 \frac{Z_{k+1}(X,t/\abs{t})}{\abs{t}^{k+2}}g(t)\dd t+O(r^{k+1}).
\end{equation}
If, in addition,
\begin{equation}\label{integrable}
 \int_{B'_R}\frac{\abs{g(t)}}{\abs{t}^{k+2}}\dd t<\infty,
\end{equation}
then there exists an even homogeneous harmonic polynomial $A_{k+1}$ of degree $k+1$, possibly zero, such that as $X\to0$,
\begin{equation}\label{taylor}
 U(X)=A(X)+A_{k+1}(X)+o(\abs{X}^{k+1}).
\end{equation}
Moreover, if $\abs{g(t)}\le C\abs{t}^{k+1/2}$ on $B'_R$, then the remainder in \eqref{taylor} is $O(\abs{X}^{k+3/2})$.
\end{lemma}

\begin{proof}
Fix $0<r<R/4$ and let $\abs{X}\le r$. We split the integral in \eqref{layer} at $\abs{t}=2r$. On the inner disk, writing $X=(s,z)$, we have
\[
 \int_{\abs{t}\le 2r}\frac{\abs{g(t)}}{\abs{X-(t,0)}}\dd t
 \le Cr^k\int_{\abs{s-t}\le 3r}\frac{\dd t}{\abs{s-t}}\le Cr^{k+1}.
\]
On the annulus $2r<\abs{t}<R$, we expand the kernel by scaling:
\begin{equation}\label{kernel}
 \frac{1}{\abs{X-(t,0)}}=\sum_{j=0}^\infty
 \frac{Z_j(X,t/\abs{t})}{\abs{t}^{j+1}},\qquad \abs{X}<\abs{t}.
\end{equation}
For $0\le j\le k$, extending the integral of the $j$-th term in \eqref{kernel} against $g$ from $\{2r<\abs{t}<R\}$ to the full disk $B'_R$ incurs an error of at most
\[
 Cr^j\int_0^{2r}\rho^{k-j}\dd\rho\le Cr^{k+1}.
\]
Adding $1/(2\pi)$ times these integrals over $B'_R$ to the degree-$k$ Taylor polynomial of $H$ at $0$ defines an even harmonic polynomial $A$ of degree at most $k$, while the Taylor remainder of $H$ is $O(r^{k+1})$.

At degree $j=k+1$, the integral over $B'_R$ may diverge at the origin, so we retain this term on the annulus. Since $\abs{X}/\abs{t}\le1/2$ when $\abs{t}>2r$, the tail of \eqref{kernel} starting at $j=k+2$ is bounded by $2r^{k+2}\abs{t}^{-k-3}$, and its contribution to \eqref{layer} is at most
\begin{equation}\label{tail}
 C r^{k+2}\int_{2r<\abs{t}<R}\frac{\abs{g(t)}}{\abs{t}^{k+3}}\dd t
 \le C r^{k+2}\int_{2r}^R\frac{\dd\rho}{\rho^2}\le C r^{k+1}.
\end{equation}
This establishes \eqref{annulus}.

Suppose now that \eqref{integrable} holds, and set $r=\abs{X}\in(0,R/4)$. Then the degree-$(k+1)$ term is integrable over $B'_R$ as well; adding $1/(2\pi)$ times its integral over $B'_R$ to the degree-$(k+1)$ homogeneous Taylor term of $H$ (whose remaining Taylor error is $O(r^{k+2})$) produces $A_{k+1}$. By dominated convergence, the left-hand side of \eqref{tail} is $o(r^{k+1})$ as $r\downarrow0$, since $r/\abs{t}\le1/2$ on the annulus and $r/\abs{t}\to0$ for each $t\ne0$. On the inner disk $\{\abs{t}\le2r\}$, we have $r^j\abs{t}^{-j-1}\le 2^{k+1-j}r^{k+1}\abs{t}^{-k-2}$ for $0\le j\le k+1$, so the total error from extending the integrals through degree $k+1$ to $B'_R$ is bounded by
\[
 C_k r^{k+1}\int_{\abs{t}\le2r}\frac{\abs{g(t)}}{\abs{t}^{k+2}}\dd t=o(r^{k+1}).
\]
To estimate the original potential on $\{\abs{t}\le2r\}$, fix $\delta\in(0,1)$ and partition $\{\abs{t}\le2r\}$ according to whether $\abs{s-t}<\delta r$ or $\abs{s-t}\ge\delta r$, where $X=(s,z)$. Using $\abs{g(t)}\le C(2r)^k$ on the first region yields a bound of $C\delta r^{k+1}$, whereas on the second region
\[
 \frac{1}{2\pi}\int_{\{\abs{t}\le2r,\ \abs{s-t}\ge\delta r\}}\frac{\abs{g(t)}}{\abs{X-(t,0)}}\dd t
 \le\frac{C}{\delta r}\int_{\abs{t}\le2r}\abs{g(t)}\dd t
 \le\frac{C}{\delta}r^{k+1}\int_{\abs{t}\le2r}\frac{\abs{g(t)}}{\abs{t}^{k+2}}\dd t=o(r^{k+1})
\]
for each fixed $\delta$. Letting $r\downarrow0$ and then $\delta\downarrow0$ yields \eqref{taylor}. Finally, if $\abs{g(t)}\le C\abs{t}^{k+1/2}$, direct scaling on $\{\abs{t}\le2r\}$ gives $O(r^{k+3/2})$ for both the potential and the subtracted terms through degree $k+1$, while the left-hand side of \eqref{tail} is bounded by $Cr^{k+2}\int_{2r}^R\rho^{-3/2}\dd\rho=O(r^{k+3/2})$.
\end{proof}

\subsection{Unique continuation and the leading term}
We now return to $g=\la\one_F f$. Recall that any even harmonic polynomial on $\R^3$ is uniquely determined by its restriction to $\{z=0\}$: indeed, the even harmonic extension of any polynomial $p$ on $\R^2$ is given explicitly by the finite sum
\begin{equation}\label{extend}
 \mathcal Ep(s,z)=\sum_{i\ge0}\frac{(-1)^i z^{2i}}{(2i)!}\Delta_s^i p(s).
\end{equation}
The next lemma extracts the leading term at any point of $\Sigma$ without assuming any regularity of $\p F$.

\begin{lemma}\label{lem:leading}
At any point of $\Sigma$, taken after translation to be the origin $0$, there exist a unique integer $m\ge0$ and a unique nonzero even homogeneous harmonic polynomial $P_m$ of degree $m$ such that
\begin{equation}\label{leading}
 U(X)=P_m(X)+O(\abs{X}^{m+1/2})\qquad\text{as }X\to0.
\end{equation}
\end{lemma}

\begin{proof}
If $f(0)\ne0$, then \eqref{leading} holds immediately with $m=0$ and $P_0=f(0)$ by the local $C^{1/2}$ regularity of $U$ established in \eqref{layer}--\eqref{layer-holder}.

Assume therefore that $f(0)=0$, so that $U(X)=O(\abs{X}^{1/2})$. Suppose inductively that $U(X)=O(\abs{X}^{k+1/2})$ for some integer $k\ge0$. Then $\abs{g(t)}\le\la\abs{f(t)}\le C\abs{t}^{k+1/2}$ on $B'_R$, and Lemma~\ref{lem:layer} gives
\[
 U(X)=A(X)+A_{k+1}(X)+O(\abs{X}^{k+3/2})\qquad\text{as }X\to0.
\]
Comparing with the induction hypothesis $U(X)=O(\abs{X}^{k+1/2})$ along rays forces $A\equiv0$. If $A_{k+1}\not\equiv0$, we obtain \eqref{leading} with $m=k+1$ and $P_m=A_{k+1}$; otherwise $U(X)=O(\abs{X}^{k+3/2})$ and the induction continues to $k+1$.

If this process never terminated, $u$ would vanish to infinite order at $0$. However, $\p\Omega$ is flat on $B'_R$ and the Robin potential $\la\one_F$ belongs to $L^\infty(B'_R)\subset L^s(B'_R)$ for every $s>2$. By the local strong unique continuation theorem for Robin problems \cite[Theorem~1.1(a)]{LiR}, $u$ would vanish identically near $0$ in $\Omega$, and hence throughout the connected domain $\Omega$ by interior analyticity, contradicting the non-triviality of $u$. Thus the induction terminates at a finite integer $m\ge1$. Uniqueness of $m$ and $P_m$ follows directly from homogeneity, and $P_m(\cdot,0)\not\equiv0$ by \eqref{extend}.
\end{proof}

\subsection{The logarithmic term}
Suppose now that $0\in\Gamma$, and write $p_m=P_m(\cdot,0)$ and $n=m+1$. By Lemma~\ref{lem:leading}, we have $\abs{g(t)}\le C\abs{t}^m$ on $B'_R$, so Lemma~\ref{lem:layer} applies with $k=m$. Since the integral in \eqref{annulus} is $O(r^n\log(1/r))=o(r^{m+1/2})$, comparing \eqref{annulus} with \eqref{leading} identifies $A=P_m$. Furthermore, replacing $f(t)$ by $p_m(t)$ in the integral over $F\cap\{2r<\abs{t}<R\}$ incurs an error of at most $Cr^n\int_{2r}^R\rho^{-1/2}\dd\rho=O(r^n)$ by \eqref{leading}. Consequently, uniformly for $\abs{X}\le r<R/4$,
\begin{equation}\label{border}
 U(X)-P_m(X)=\frac{\la}{2\pi}
 \int_{F\cap\{2r<\abs{t}<R\}}
 \frac{p_m(t)Z_n(X,t/\abs{t})}{\abs{t}^{n+1}}\dd t+O(r^n).
\end{equation}

\begin{proof}[Proof of Theorem~\ref{thm:edge}]
Choose $R\in(0,r_0]$ small enough that $B_{2R}^-\subset\Omega$ and $B'_{2R}\subset\Sigma$. In the coordinates $s=(x,y)$ of \eqref{dini}, on each circle $\p B'_\rho$ ($0<\rho<R$) the symmetric difference between $F$ and the half-plane $\{x>0\}$ is contained in $\{\abs{x}\le\rho\,\omega_0(\rho)\}$ and therefore has angular measure at most $C\omega_0(\rho)$. Taking $r=\abs{X}\in(0,R/4)$, we may replace $F$ by $\{x>0\}$ in \eqref{border} at the cost of an error bounded by $Cr^n\int_{2r}^R\omega_0(\rho)\dd\rho/\rho=O(r^n)$. Passing to polar coordinates $t=\rho\zeta$ on $\{x>0\}\cap\{2r<\abs{t}<R\}$, we see that the homogeneities of $p_m$ and $\abs{t}^{-n-1}$ leave $\rho^{-1}\dd\rho$ in the radial integral. Since $\int_{2r}^R\dd\rho/\rho=\log(1/r)+O(1)$, \eqref{border} yields \eqref{edge} with
\begin{equation}\label{moment}
 Q_n(X)=\frac{\la}{2\pi}\int_{\Ss^1\cap\{\zeta_1>0\}}
 p_m(\zeta)Z_n(X,\zeta)\dd S_\zeta.
\end{equation}

By construction, $Q_n$ is an even homogeneous harmonic polynomial of degree $n=m+1$. To verify that $Q_n\not\equiv0$, we use the reproducing identity
\begin{equation}\label{pair}
 \int_{\Ss^2}Y(\eta)Z_n(\eta,\zeta)\dd S_\eta
 =\frac{4\pi}{2n+1}Y(\zeta^0),
\end{equation}
valid for every homogeneous harmonic polynomial $Y$ of degree $n$ and every $\zeta\in\Ss^1$. Indeed, for $\tau\in[0,1)$ and $\eta\in\Ss^2$, applying \eqref{kernel} with $X=\tau\eta$ and $t=\zeta$ and using $\abs{\tau\eta-\zeta^0}=\abs{\eta-\tau\zeta^0}$, we obtain
\[
 \frac{1-\tau^2}{\abs{\eta-\tau\zeta^0}^3}
 =(1+2\tau\p_\tau)\frac{1}{\abs{\eta-\tau\zeta^0}}
 =\sum_{j=0}^\infty(2j+1)\tau^j Z_j(\eta,\zeta).
\]
Integrating against $Y(\eta)/(4\pi)$ over $\Ss^2$ and equating the coefficients of $\tau^n$ via Poisson's integral formula for $Y(\tau\zeta^0)=\tau^n Y(\zeta^0)$ yields \eqref{pair}.

Pairing $Q_n$ against the degree-$n$ even homogeneous harmonic polynomial $Y=\mathcal E(xp_m)$ via \eqref{moment} and \eqref{pair}, we find
\[
 \int_{\Ss^2}YQ_n\dd S=\frac{2\la}{2n+1}
 \int_{\Ss^1\cap\{\zeta_1>0\}}\zeta_1 p_m(\zeta)^2\dd S_\zeta>0,
\]
because the nonzero homogeneous polynomial $p_m$ cannot vanish on an open arc of $\Ss^1$, whereas $\zeta_1>0$ on the open semicircle. Hence $Q_n\not\equiv0$. Finally, uniqueness of $Q_n$ follows by dividing $U-P_m$ along rays by $r^n\log(1/r)$ and letting $r\downarrow0$.
\end{proof}

Finally, we record the formulas for $Q_1$ and $Q_2$ used in the introduction. Since
\[
 Z_0=1,\qquad Z_1=X\cdot\zeta^0,\qquad
 Z_2=\tfrac12\big(3(X\cdot\zeta^0)^2-\abs{X}^2\big),
\]
substituting $Z_1$ and $Z_2$ into \eqref{moment} with $p_0=f(0)$ and $p_1=ax+by$ yields
\begin{equation}\label{firsttwo}
 Q_1(X)=\frac{\la}{\pi}f(0)x,\qquad
 Q_2(X)=\frac{\la}{2\pi}\big(a(x^2-z^2)+2bxy\big).
\end{equation}

\section{Bending of nodal lines}\label{sec:bend}

We now turn to the proof of Theorem~\ref{thm:bend}. Suppose that $0\in\Gamma$ is a simple zero of $f|_\Gamma$, and write $a=f_x(0)$, $b=f_y(0)\ne0$, and $\sigma=-a/b$. Set $p_1(s)=P_1(s,0)=ax+by=b(y-\sigma x)$ and $q_2(s)=Q_2(s,0)=\frac{\la}{2\pi}(ax^2+2bxy)$. By Theorem~\ref{thm:edge} and \eqref{firsttwo}, for $r=\abs{s}$ we have
\[
 f(x,y)=b(y-\sigma x)+\frac{\la}{2\pi}(ax^2+2bxy)\log(1/r)+O(r^2)\qquad\text{as }s=(x,y)\to0.
\]
Consequently, any zero $s=(x,y)$ of $f$ near $0$ satisfies $y-\sigma x=O(r^2\log(1/r))$. In particular, $r$ is comparable to $\abs{x}$ (so $x\ne0$ whenever $s\ne0$), $\log(1/r)=\log(1/\abs{x})+O(1)$, and all sufficiently small zeros lie in the double cone $\{\abs{y-\sigma x}\le\abs{x}\}$. Substituting $y=\sigma x+O(x^2\log(1/\abs{x}))$ into the logarithmic term and using $a+2b\sigma=b\sigma$, we find
\[
 y=\sigma x-\frac{\la\sigma}{2\pi}x^2\log(1/\abs{x})+O(x^2).
\]
This already exhibits the leading logarithmic bending in \eqref{bend}, but Theorem~\ref{thm:edge} alone neither proves that the zero set is a single curve near $0$ nor resolves its curvature: its $O(r^2)$ error is purely pointwise, and even when $\Gamma$ is smooth, \eqref{climb} prevents $f$ from being $C^1$ across $\Gamma$ at nearby points where $f\ne0$, so the implicit function theorem cannot be applied directly at $0$. To obtain \eqref{bend} with a $C^2$ remainder, we first refine Theorem~\ref{thm:edge} (for $m=1$) to $o(\abs{X}^2)$ with a single quadratic polynomial across $\Gamma$, next upgrade this expansion to $C^2$ convergence on compact sets away from $\{x=0\}$ via boundary Schauder estimates, and finally rescale the zero set onto a fixed domain away from the edge.

\subsection{Refined second-order expansion}

In Section~\ref{sec:edge}, Theorem~\ref{thm:edge} was obtained by applying \eqref{annulus} in Lemma~\ref{lem:layer} directly to $g=\la\one_F f$ and only afterward approximating $f$ by $p_1$ and $F$ by $\{x>0\}$, leaving an $O(\abs{X}^2)$ remainder. To refine this remainder to $o(\abs{X}^2)$, we instead subtract an explicit model potential $M$ solving $-\Delta M=2\la\one_{\{x>0\}}p_1\,\HH^2\lfloor_{\{z=0\}}$ on $\R^3$ before expanding; the difference density then satisfies the integrability condition \eqref{integrable} of Lemma~\ref{lem:layer}, yielding a single quadratic harmonic polynomial directly from \eqref{taylor}. Because $M$ is singular along the tangent line $\{x=z=0\}$ of $\Gamma$, its logarithmic factor involves $\sqrt{x^2+z^2}$, which reduces on $\{z=0\}$ to $\log(1/\abs{x})$ rather than $\log(1/\abs{s})$.

\begin{lemma}\label{lem:trace}
Assume that $F$ satisfies \eqref{dini} at $0\in\Gamma$, and let $u$ be a mode of \eqref{model} with leading polynomial $P_1(X)=ax+by$ at $0$. With $p_1=P_1(\cdot,0)$ and $Q_2$, $q_2=Q_2(\cdot,0)$ given by \eqref{firsttwo}, set
\[
 M(X)=Q_2(X)\log\frac{1}{\sqrt{x^2+z^2}}
 -\la p_1(s)\abs{z}\left(1-\frac{\arg(x+i\abs{z})}{\pi}\right)
\]
on $\R^3$ (using $\arg(x+i\abs{z})\in[0,\pi]$ and $M=0$ on $\{x=z=0\}$). Then there exists an even homogeneous harmonic polynomial $A_2$ of degree $2$, possibly zero, such that
\begin{equation}\label{refined3d}
 U(X)=P_1(X)+M(X)+A_2(X)+o(\abs{X}^2)\qquad\text{as }X\to0.
\end{equation}
In particular, setting $A=A_2(\cdot,0)$,
\begin{equation}\label{trace-exp}
 f(s)=p_1(s)+q_2(s)\log\frac{1}{\abs{x}}+A(s)+o(\abs{s}^2)\qquad\text{as }s=(x,y)\to0,
\end{equation}
where $q_2(s)\log(1/\abs{x})$ vanishes on $\{x=0\}$.
\end{lemma}

\begin{proof}
Write $w=x+i\abs{z}$ and $\log w=\log\abs{w}+i\theta$ with $\theta=\arg w\in[0,\pi]$ for $(x,z)\ne(0,0)$. Expanding \eqref{firsttwo} gives
\[
 M(X)=-\frac{\la}{2\pi}\operatorname{Re}\big((aw^2+2byw)\log w\big)-\la p_1(s)\abs{z}.
\]
Since $\abs{Q_2(X)}\le C\abs{w}\abs{X}$ and $\abs{1-\theta/\pi}\le1$, we have $M\in C(\R^3)$ with $M(s,0)=q_2(s)\log(1/\abs{x})$; for $\abs{X}<e^{-1}$, monotonicity of $t\mapsto t\log(1/t)$ on $(0,e^{-1})$ yields $\abs{w}\log(1/\abs{w})\le\abs{X}\log(1/\abs{X})$, so $M(X)=O(\abs{X}^2\log(1/\abs{X}))$.

Clearly $M$ is even in $z$. On $\{z<0\}$, writing $\tilde z=-z>0$ so $w=x+i\tilde z$ lies in the open upper half-plane, $(aw^2+2byw)\log w$ is holomorphic in $w$ and linear in $y$, while $p_1(s)\tilde z$ is harmonic; hence $M$ is smooth and harmonic on $\{z\ne0\}$. Since $\p_z=-\p_{\tilde z}$ and $\p_{\tilde z}\operatorname{Re}F(w)=-\operatorname{Im}F'(w)$ for $F(w)=(aw^2+2byw)\log w$, we find on $\{z<0\}$
\begin{equation}\label{model-dz}
 \p_z M(X)=\la p_1(s)\left(1-\frac{\theta}{\pi}\right)-\frac{\la a}{2\pi}\big(2\tilde z\log\abs{w}+\tilde z\big).
\end{equation}
Thus $\p_z M$ is locally bounded on $\{z<0\}$ and tends to $\la\one_{\{x>0\}}p_1(s)$ as $z\uparrow0$ for all $x\ne0$. For any $\varphi\in C_c^\infty(\R^3)$, Green's second identity on $\{\abs{z}>\varepsilon\}$ (using evenness of $M$ in $z$) gives
\[
 -\int_{\{\abs{z}>\varepsilon\}}M\Delta\varphi\dd X
 =\int_{\R^2}\Big[\p_z M(s,-\varepsilon)\big(\varphi(s,-\varepsilon)+\varphi(s,\varepsilon)\big)
 +M(s,-\varepsilon)\big(\p_z\varphi(s,\varepsilon)-\p_z\varphi(s,-\varepsilon)\big)\Big]\dd s.
\]
Letting $\varepsilon\downarrow0$ via dominated convergence yields $-\Delta M=2\la\one_{\{x>0\}}p_1\,\HH^2\lfloor_{\{z=0\}}$ in $\mathcal D'(\R^3)$.

Now choose $R\in(0,r_0]$ with $B_{2R}^-\subset\Omega$ and $B'_{2R}\subset\Sigma$. Then $-\Delta(U-M)=2g_1\,\HH^2\lfloor_{\{z=0\}}$ in $B_{2R}$ with
\[
 g_1=\la\one_F(f-p_1)+\la(\one_F-\one_{\{x>0\}})p_1.
\]
As in \eqref{layer}, subtracting the single-layer potential of $g_1\one_{B'_R}$ and applying Weyl's lemma shows that $U-M$ has the representation \eqref{layer} on $B_R$ with density $g_1$. By Lemma~\ref{lem:leading} and \eqref{dini}, the first term of $g_1$ is $O(\abs{t}^{3/2})$, while the second is $O(\abs{t})$ on $(F\triangle\{t_1>0\})\cap B'_R$, which has angular measure $O(\omega_0(\rho))$ on $\p B'_\rho$. Hence $\abs{g_1(t)}\le C\abs{t}$ on $B'_R$ and
\[
 \int_{B'_R}\frac{\abs{g_1(t)}}{\abs{t}^3}\dd t
 \le C\int_0^R\big(\rho^{1/2}+\omega_0(\rho)\big)\frac{\dd\rho}{\rho}<\infty.
\]
Applying \eqref{taylor} in Lemma~\ref{lem:layer} (with $k=1$) to $U-M$ gives $U-M=A_{\le1}+A_2+o(\abs{X}^2)$ as $X\to0$, where $A_{\le1}$ and $A_2$ are even harmonic polynomials of degree at most $1$ and homogeneous of degree $2$, respectively. Since $M(X)=o(\abs{X}^{3/2})$, comparing with Lemma~\ref{lem:leading} forces $A_{\le1}=P_1$. This proves \eqref{refined3d}, and restricting to $\{z=0\}$ yields \eqref{trace-exp}.
\end{proof}

\subsection{Differentiating the expansion away from the edge}

To differentiate \eqref{trace-exp} along the nodal set, we rescale the remainder in \eqref{refined3d} and apply local boundary Schauder estimates away from $\{x=0\}$. Because $u$ is initially only a weak solution of \eqref{model}, we also verify smoothness of $u$ up to $\Sigma\setminus\Gamma$.

\begin{lemma}\label{lem:schauder}
Every mode $u$ of \eqref{model} is smooth up to $\Sigma\setminus\Gamma$. Moreover, under the assumptions of Lemma~\ref{lem:trace}, with $A=A_2(\cdot,0)$ as in \eqref{trace-exp}, we have as $r\downarrow0$,
\begin{equation}\label{c2conv}
 \frac{f(rs)-rp_1(s)}{r^2}
 =q_2(s)\log\frac{1}{r\abs{x}}+A(s)+E_r(s),
 \qquad E_r\longrightarrow0\quad\text{in }C^2_{\mathrm{loc}}(\{x\ne0\}).
\end{equation}
\end{lemma}

\begin{proof}
We first verify smoothness up to $\Sigma\setminus\Gamma$. Fix $X_0=(s_0,0)$ with $s_0\in\Sigma\setminus\Gamma$, and choose $\delta>0$ so that $B_{2\delta}^-(X_0)\subset\Omega$ and $B'_{2\delta}(s_0)$ lies strictly in $F$ ($\tau=\la$) or in $\Sigma\setminus\overline F$ ($\tau=0$). Let $\eta_\varepsilon$ be a standard radial mollifier on $\R^2$ supported in $B'_\varepsilon$, and set $u_\varepsilon(s,z)=(\eta_\varepsilon*u(\cdot,z))(s)$ on $B_{5\delta/4}^-(X_0)$ for $0<\varepsilon<\delta/4$. Testing \eqref{weak} with $\eta_\varepsilon*\varphi(\cdot,z)$ shows that $u_\varepsilon$ is harmonic and satisfies $\p_z u_\varepsilon=\tau u_\varepsilon$ weakly on $B'_{5\delta/4}(s_0)$. Since $u$ is continuous on $\overline{B_{3\delta/2}^-(X_0)}$ by \eqref{layer}--\eqref{layer-holder}, every $D_s^\beta u_\varepsilon$ is continuous on $\overline{B_{5\delta/4}^-(X_0)}$; integrating $\p_{zz}(D_s^\beta u_\varepsilon)=-\Delta_s(D_s^\beta u_\varepsilon)$ from $z=-\delta/2$ (where $u_\varepsilon$ is smooth) up to $z=0$ and iterating via $\p_{zz}=-\Delta_s$ gives $u_\varepsilon\in C^\infty(\overline{B_\delta^-(X_0)})$, so $\p_z u_\varepsilon=\tau u_\varepsilon$ holds classically on $B'_\delta(s_0)$. Fix $\gamma\in(0,1)$. By \cite[Lemma~6.29]{GT}, $\norm{u_\varepsilon}_{C^{2,\gamma}(\overline{B_{\delta/2}^-(X_0)})}\le C\norm{u_\varepsilon}_{L^\infty(B_\delta^-(X_0))}\le C\norm{u}_{L^\infty(B_{3\delta/2}^-(X_0))}$ uniformly in $\varepsilon$, so letting $\varepsilon\downarrow0$ yields $u\in C^{2,\gamma}(\overline{B_{\delta/2}^-(X_0)})$. Inductively, once $u\in C^{k+2,\gamma}(\overline{B_\rho^-(X_0)})$, every $D_s^\beta u_\varepsilon$ ($\abs{\beta}\le k+2$) solves the same harmonic--Robin problem and equals $\eta_\varepsilon*(D_s^\beta u)$ on $B_{\rho-\varepsilon}^-(X_0)$, with $L^\infty$ norm bounded uniformly in $\varepsilon$; applying \cite[Lemma~6.29]{GT}, letting $\varepsilon\downarrow0$, and using $\p_{zz}u=-\Delta_s u$ gives $u\in C^{k+4,\gamma}(\overline{B_{\rho/2}^-(X_0)})$. Thus $u$ is smooth up to $\Sigma\setminus\Gamma$.

Now assume the hypotheses of Lemma~\ref{lem:trace}, choose $R\in(0,r_0]$ with $B_{2R}^-\subset\Omega$ and $B'_{2R}\subset\Sigma$, and define on $B_{2R/r}^-$
\[
 \widetilde E_r(X)=\frac{u(rX)-P_1(rX)-M(rX)-A_2(rX)}{r^2}.
\]
By \eqref{refined3d}, $\widetilde E_r\to0$ uniformly on compact subsets of $\{z\le0\}$ as $r\downarrow0$, and $\widetilde E_r(s,0)=E_r(s)$ on $\{z=0\}$. Fix $X_0=(s_0,0)$ with $x_0\ne0$ and $0<\eta<\abs{x_0}/2$. Since $\psi(ry)/r\to0$ uniformly on bounded sets by \eqref{dini}, for small $r\in(0,1/2)$ we have $B_\eta^-(X_0)\subset B_{R/r}^-$ and $rB'_{3\eta/2}(s_0)$ lies strictly in $F$ ($x_0>0$, $\tau=\la$) or in $\Sigma\setminus\overline F$ ($x_0<0$, $\tau=0$). Because $\abs{x}>\abs{x_0}/2$ on $\overline{B_\eta^-(X_0)}$, $M(r\,\cdot)$ is smooth and harmonic there (via a holomorphic branch of $\log(x-iz)$), and $u(r\,\cdot)$ is smooth there by the first part; hence $\widetilde E_r\in C^\infty(\overline{B_\eta^-(X_0)})$ is harmonic in $B_\eta^-(X_0)$. On $B'_\eta(s_0)$, using $\p_z[u(r\,\cdot)]=r\tau u(r\,\cdot)$, $\p_z P_1=\p_z A_2=0$, and $\p_z[M(r\,\cdot)]\big|_{z=0^-}=r^2\tau p_1$ from \eqref{model-dz}, we obtain
\[
 \p_z\widetilde E_r-r\tau\widetilde E_r
 =r\tau\left(q_2\log\frac{1}{r\abs{x}}+A\right)
 \qquad\text{on }B'_\eta(s_0).
\]
Since the Robin coefficient $-r\tau$ stays uniformly bounded and the boundary datum has $C^{1,\gamma}(\overline{B'_\eta(s_0)})$ norm $O(r\log(1/r))$, \cite[Lemma~6.29]{GT} yields
\[
 \norm{\widetilde E_r}_{C^{2,\gamma}(\overline{B_{\eta/2}^-(X_0)})}
 \le C\Big(\norm{\widetilde E_r}_{L^\infty(B_\eta^-(X_0))}+r\log(1/r)\Big)
 \longrightarrow0\qquad\text{as }r\downarrow0.
\]
Covering any compact subset of $\{x\ne0\}$ by finitely many disks $B'_{\eta/2}(s_0)$ yields $E_r=\widetilde E_r(\cdot,0)\to0$ in $C^{2,\gamma}_{\mathrm{loc}}(\{x\ne0\})$, proving \eqref{c2conv}.
\end{proof}

\subsection{Rescaling the nodal curve}

We now complete the proof of Theorem~\ref{thm:bend}. Rather than tracking derivatives of the nodal curve directly as $x\to0$, we rescale the zero set onto the fixed domain $1/2\le\abs{t}\le2$ away from the edge; there Lemma~\ref{lem:schauder} makes the curve a small $C^2$ perturbation of the tangent line, from which the common limit of $h''(x)$ across $\Gamma$ follows directly.

\begin{proof}[Proof of Theorem~\ref{thm:bend}]
As noted at the start of this section, all zeros of $f$ sufficiently close to $0$ lie in the double cone $\{\abs{y-\sigma x}\le\abs{x}\}$, whose two halves $x>0$ and $x<0$ lie strictly in $F$ and $\Sigma\setminus\overline F$ near $0$ since $\psi(y)=o(\abs{y})$; hence $f$ is smooth there for $x\ne0$ by Lemma~\ref{lem:schauder}. Set $I=\{t\in\R:1/2\le\abs{t}\le2\}$ and $\mathcal C=\{(t,w)\in\R^2:t\in I,\ \abs{w-\sigma t}\le\abs{t}\}$, and for small $r>0$ define $f_r(t,w)=f(rt,rw)/r$ and $L_r(t)=\log(1/(r\abs{t}))$ on $\mathcal C$. By Lemma~\ref{lem:schauder},
\[
 G_r(t,w):=f_r(t,w)-b(w-\sigma t)
 =r\big(q_2(t,w)L_r(t)+A(t,w)+E_r(t,w)\big),
\]
with $E_r\to0$ in $C^2(\mathcal C)$. Since $L_r(t)=\log(1/r)-\log\abs{t}$ satisfies $\norm{L_r}_{C^2(I)}\le C\log(1/r)$ for $r\in(0,1/2)$ and $q_2,A$ are fixed polynomials, we obtain
\begin{equation}\label{Gr-bound}
 \norm{G_r}_{C^2(\mathcal C)}\le Cr\log(1/r)
\end{equation}
for all sufficiently small $r>0$.

For each sufficiently small $x\ne0$, taking $r=\abs{x}$ and $t=\operatorname{sgn}(x)\in\{\pm1\}$ in \eqref{Gr-bound} shows that $f_r(t,\sigma t\pm1)$ has the sign of $\pm b$ while $\abs{(f_r)_w}\ge\abs{b}/2$ on $\{\abs{w-\sigma t}\le1\}$. Since $f_r(t,w)=f(x,rw)/r$ and $(f_r)_w(t,w)=f_y(x,rw)$, it follows that $f(x,\cdot)$ vanishes at a unique point $y=y(x)$ in $\{\abs{y-\sigma x}\le\abs{x}\}$, which (with $y(0)=0$) describes the entire zero set of $f$ near $0$ and is smooth for $x\ne0$ by the implicit function theorem. For small $r>0$, the rescaled graph $Y_r(t):=y(rt)/r$ on $I$ satisfies $(t,Y_r(t))\in\mathcal C$ and $b(Y_r-\sigma t)+G_r(t,Y_r)=0$, so $\abs{Y_r(t)-\sigma t}\le Cr\log(1/r)$. Differentiating $b(Y_r-\sigma t)+G_r(t,Y_r)=0$ once and twice in $t$ yields, along $(t,Y_r(t))$,
\[
 Y_r'-\sigma=-\frac{(G_r)_t+\sigma(G_r)_w}{b+(G_r)_w},
 \qquad
 Y_r''=-\frac{D^2G_r\big[(1,Y_r'),(1,Y_r')\big]}{b+(G_r)_w}.
\]
Since $\abs{b+(G_r)_w}\ge\abs{b}/2$ and $\abs{Y_r'}$ is uniformly bounded on $I$, \eqref{Gr-bound} implies $\norm{Y_r(t)-\sigma t}_{C^2(I)}\le Cr\log(1/r)$. In particular, $E_r(t,Y_r(t))\to0$ in $C^2(I)$ by the chain rule.

Now set $h(x)=y(x)-\sigma x+\frac{\la\sigma}{2\pi}x^2\log(1/\abs{x})$ for $x\ne0$ and $h(0)=0$. Writing $Y_r=\sigma t+(Y_r-\sigma t)$ and using $a+2b\sigma=b\sigma$, we have
\[
 q_2(t,Y_r)=\frac{\la b\sigma}{2\pi}t^2+\frac{\la b}{\pi}t(Y_r-\sigma t).
\]
Dividing $b(Y_r-\sigma t)+G_r(t,Y_r)=0$ by $r$ and recognizing $b\,h(rt)/r^2=b(Y_r-\sigma t)/r+\frac{\la b\sigma}{2\pi}t^2L_r(t)$ produces the exact cancellation
\[
 b\,\frac{h(rt)}{r^2}
 =-A(t,Y_r(t))-E_r(t,Y_r(t))-\frac{\la b}{\pi}\,tL_r(t)\big(Y_r(t)-\sigma t\big).
\]
As $r\downarrow0$, the last term is $O(r\log^2(1/r))$ in $C^2(I)$, $E_r(t,Y_r(t))\to0$ in $C^2(I)$, and $A(t,Y_r(t))\to A(t,\sigma t)=t^2A(1,\sigma)$ in $C^2(I)$ for both signs of $t\in I$ by homogeneity of $A$. Hence
\begin{equation}\label{h-c2}
 \frac{h(rt)}{r^2}\longrightarrow-\frac{A(1,\sigma)}{b}\,t^2
 \qquad\text{in }C^2(I)\text{ as }r\downarrow0,
\end{equation}
where differentiation is in $t$ at fixed $r$.

Since the first two $t$-derivatives of $h(rt)/r^2$ are $h'(rt)/r$ and $h''(rt)$, evaluating \eqref{h-c2} and its first two derivatives at $t=\pm1$ (so $x=rt=\pm r$ and $r=tx$) gives $h(x)=O(x^2)$---hence $h'(0)=0$---together with
\[
 \lim_{x\to0}\frac{h'(x)}{x}=\lim_{x\to0}h''(x)=-\frac{2A(1,\sigma)}{b}.
\]
The first limit implies $h'(x)\to0$ and existence of $h''(0)=-2A(1,\sigma)/b$, while the second proves continuity of $h''$ at $0$. Thus $h\in C^2$ near $0$ with $h(0)=h'(0)=0$, establishing \eqref{bend}. Finally, since $x\mapsto x^2\log(1/\abs{x})$ (extended by $0$ at $0$) is $C^1$ with vanishing derivative at $0$ and satisfies $\frac{\dd^2}{\dd x^2}\big(x^2\log(1/\abs{x})\big)=2\log(1/\abs{x})-3$ for $x\ne0$, the nodal curve $y=y(x)$ is $C^1$ across $0$ with $y'(0)=\sigma$, and (as $\la>0$) is $C^2$ across $\Gamma$ if and only if $\sigma=0$, i.e., precisely when it meets $\Gamma$ orthogonally.
\end{proof}

\section{Location of the high spots}\label{sec:high}

We now prove Theorem~\ref{thm:high}. Observe first that when $\p F$ is $C^{1,\mathrm{Dini}}$, the absence of high spots on $\Gamma$ follows immediately from Theorem~\ref{thm:edge}. Indeed, suppose that $f$ attains its maximum on $\overline F$ at $0\in\Gamma$. Since $f$ is nontrivial on $F$ and has zero mean there, we have $f(0)>0$. Thus $m=0$, and along the inward normal \eqref{climb} gives
\[
 f(x,0)-f(0)=\frac{\la}{\pi}f(0)\,x\log(1/x)+O(x)>0
\]
for all sufficiently small $x>0$, a contradiction. The same argument applies to $-f$.

To pass from this observation to Theorem~\ref{thm:high}, two difficulties must be addressed. First, the error in \eqref{climb} may depend on the mode, whereas \eqref{gap} asserts a uniform relative drop across a collar of width $c_0/\la$. Second, a Lipschitz edge need not admit a tangent line, so Theorem~\ref{thm:edge} does not apply directly.

To address both issues, we first establish a scale-invariant local lower bound for a normalized deficit equation across a Lipschitz interface (Lemma~\ref{lem:gap}), combining a Harnack-based H\"older estimate with a one-sided version of the $m=0$ single-layer expansion from Section~\ref{sec:edge}. We then deduce Theorem~\ref{thm:high} by rescaling the deficit $\max_{\overline F}(\pm f)\mp u$ near the edge at the natural scale $1/\la$.

\begin{lemma}\label{lem:gap}
Let $\chi=\one_{\{x>\phi(y)\}}$ on $B'_2$, where $\phi(0)=0$ and $\operatorname{Lip}\phi\le M$. Suppose that $w\in H^1(B_2)\cap C(B_2)$ is nonnegative, even in $z$, and satisfies
\begin{equation}\label{bar}
 -\Delta w=2\chi(\mu w-1)\,\HH^2\lfloor_{\{z=0\}}\qquad\text{in }B_2
\end{equation}
in the distributional sense for some $\mu\in[0,1]$. Then there exist constants $c_0',c_1'\in(0,1)$, depending only on $M$, such that $w(\cdot,0)\ge c_1'$ on $\overline{B'_{c_0'}}$.
\end{lemma}

\begin{proof}
If $w(\cdot,0)>1$ everywhere on $B'_{1/8}$, then the conclusion holds trivially for any $c_0'\in(0,1/8)$ and $c_1'\in(0,1)$. We may therefore assume that $w(P_0)\le1$ at some point $P_0\in B'_{1/8}$.

\smallskip
\noindent\emph{Step 1: Uniform H\"older estimate.}
We first show that
\begin{equation}\label{holder}
 \norm{w}_{C^{1/2}(B_{1/4})}\le C
\end{equation}
for an absolute constant $C$. To absorb the surface measure in \eqref{bar} into a bounded drift, set $v=1+w\ge1$ and define the vector field
\[
 V(s,z)=\operatorname{sgn}(z)\,\beta(s)e_3,\qquad
 \beta(s)=\chi(s)\frac{1-\mu w(s,0)}{1+w(s,0)},\qquad e_3=(0,0,1).
\]
Since $w\ge0$ and $\mu\in[0,1]$, we have $\abs{1-\mu w}\le1+w$, so $\abs{V}\le1$ everywhere in $B_2$. For any $\varphi\in C_c^\infty(B_2)$, integrating $\p_z(v\varphi)$ in $z$ separately on $\{z>0\}$ and $\{z<0\}$, and using $\beta(s)v(s,0)=\chi(s)\big(1-\mu w(s,0)\big)$ together with \eqref{bar} (and $Dv=Dw$), yields
\[
 \int_{B_2}V\cdot D(v\varphi)\dd X
 =-2\int_{B'_2}\beta v\varphi\dd s
 =\int_{B_2}Dv\cdot D\varphi\dd X.
\]
Expanding $D(v\varphi)=\varphi Dv+vD\varphi$ shows that $v$ is a positive weak solution of the divergence-form equation $\operatorname{div}(Dv-vV)+V\cdot Dv=0$ in $B_2$. Since $P_0\in B'_{1/8}\subset B_{1/2}$ and $v(P_0)\le2$, the interior Harnack inequality \cite[Theorem~8.20]{GT} gives
\[
 \sup_{B_{1/2}}v\le C\inf_{B_{1/2}}v\le Cv(P_0)\le2C
\]
for an absolute constant $C$. Hence $w$ and the surface density $\chi(\mu w-1)$ are bounded on $B_{1/2}$ and $B'_{1/2}$, respectively, by absolute constants. Applying the decomposition \eqref{layer} on $B_{1/2}$, we see from \eqref{layer-holder} that both the single-layer potential and the harmonic part $H$ are bounded on $B_{1/2}$ by absolute constants; combining \eqref{layer-holder} with the interior gradient estimate for $H$ on $B_{1/4}$ proves \eqref{holder}.

\smallskip
\noindent\emph{Step 2: Lower bound at the origin.}
We next show that $w(0)\ge2c_1'$ for a constant $c_1'=c_1'(M)\in(0,1/4]$. This is immediate if $w(0)>1/2$, so assume $w(0)\le1/2$. Decomposing $w$ as in \eqref{layer} on $B_R$ with $R=1/4$ (where the harmonic part is again bounded by an absolute constant), we apply \eqref{annulus} with $k=0$ at the inward point $X=(h,0,0)$ for $0<h<R/4$. Writing $A_h=\{2h<\abs{t}<R\}$, we have $Z_1(X,t/\abs{t})=ht_1/\abs{t}$, while the constant term in \eqref{annulus} is $w(0)$ (evaluating at $X=0$). Moreover, by \eqref{holder} and $\mu\in[0,1]$, replacing $\mu w(t,0)-1$ by $\mu w(0)-1$ on $A_h$ incurs an error of at most $Ch\int_{2h}^R\rho^{-1/2}\dd\rho\le Ch$. Consequently,
\[
 w(h,0,0)-w(0)=\frac{\mu w(0)-1}{2\pi}\,h
 \int_{A_h}\frac{t_1}{\abs{t}^3}\chi(t)\dd t+O(h),
\]
where the implicit constant in $O(h)$ is absolute by \eqref{holder} and the proof of Lemma~\ref{lem:layer}.

To bound the annulus integral from below, reflect the half-annulus $A_h\cap\{t_1<0\}$ across $\{t_1=0\}$:
\[
 \int_{A_h}\frac{t_1}{\abs{t}^3}\chi(t)\dd t
 =\int_{A_h\cap\{t_1>0\}}\frac{t_1}{\abs{t}^3}
 \big(\chi(t_1,t_2)-\chi(-t_1,t_2)\big)\dd t.
\]
Since $t_1>-t_1$, the difference $\chi(t_1,t_2)-\chi(-t_1,t_2)$ is nonnegative on $\{t_1>0\}$; since $\abs{\phi(t_2)}\le M\abs{t_2}$, it equals $1$ throughout the sector $\{t_1>M\abs{t_2}\}$, where the polar angle satisfies $\abs{\theta}<\arctan(1/M)$. Passing to polar coordinates therefore yields
\[
 \int_{A_h}\frac{t_1}{\abs{t}^3}\chi(t)\dd t
 \ge\int_{A_h\cap\{t_1>M\abs{t_2}\}}\frac{t_1}{\abs{t}^3}\dd t
 =\frac{2}{\sqrt{1+M^2}}\log\frac{R}{2h}.
\]
Because $w(0)\le1/2$ and $\mu\in[0,1]$ imply $1-\mu w(0)\ge1/2$, using also $w(h,0,0)\ge0$ gives
\[
 w(0)\ge\frac{h}{2\pi\sqrt{1+M^2}}\log\frac{R}{2h}-Ch
 \qquad\text{for all }h\in(0,R/4)
\]
with an absolute constant $C$. Choosing $h=h(M)\in(0,R/4)$ sufficiently small yields $w(0)\ge2c_1'>0$ for a constant $c_1'=c_1'(M)\in(0,1/4]$.

\smallskip
\noindent\emph{Step 3: Lower bound on a small disk.}
Combining $w(0)\ge2c_1'$ with \eqref{holder}, we fix $c_0'=c_0'(M)\in(0,1/8)$ small enough that $C(c_0')^{1/2}\le c_1'$, where $C$ is the constant in \eqref{holder}. Then $w(s,0)\ge w(0)-C\abs{s}^{1/2}\ge c_1'$ for all $s\in\overline{B'_{c_0'}}$.
\end{proof}

\begin{proof}[Proof of Theorem~\ref{thm:high}]
By the local $C^{1/2}$ regularity noted after \eqref{layer}, $f$ belongs to $C(\Sigma)$ and therefore attains its extrema on the compact set $\overline F\subset\Sigma$. Set
\[
 M_+=\max_{\overline F} f,\qquad M_-=-\min_{\overline F} f.
\]
Recall that $\int_F f\dd s=0$; moreover, $f$ cannot vanish identically on $F$, since otherwise testing \eqref{weak} with $\varphi=u$ would give $Du\equiv0$ in the connected domain $\Omega$ and hence $u\equiv0$. Thus $M_+>0$ and $M_->0$. Furthermore, $\varphi=(u-M_+)_+\in H^1(\Omega)$ has zero trace on $F$, so \eqref{weak} gives $\int_\Omega\abs{D(u-M_+)_+}^2\dd X=0$; by connectedness of $\Omega$ and the vanishing trace on $F$, it follows that $u\le M_+$ throughout $\Omega$.

By compactness of $\Gamma=\p F\Subset\Sigma$ and the Lipschitz regularity of $\p F$, there exist a uniform radius $r_0>0$ and a constant $M>0$ such that for every $P\in\Gamma$, we have $B_{2r_0}^-(P)\subset\Omega$, $B'_{2r_0}(P)\subset\Sigma$, and, in suitable orthonormal coordinates $s=(x,y)$ centered at $P$,
\begin{equation}\label{chart}
 F\cap B'_{2r_0}(P)=\{x>\psi(y)\}\cap B'_{2r_0}(P),\qquad
 \psi(0)=0,\quad \operatorname{Lip}\psi\le M.
\end{equation}
Set $r_\la=\min\{r_0,1/\la\}$ and $\mu=\la r_\la\in(0,1]$. Fixing any $P\in\Gamma$ and choosing coordinates centered at $P=0$ so that \eqref{chart} holds, define on $B_2$
\[
 w(X)=\frac{1-U(r_\la X)/M_+}{\mu},\qquad
 \chi(s)=\one_F(r_\la s).
\]
Then $w\in H^1(B_2)\cap C(B_2)$ is even in $z$ and nonnegative (since $u\le M_+$ in $\Omega$). Because $\mu=\la r_\la$, rescaling $\p_z u=\la\one_F u$ gives the weak normal derivative $\p_z w=-\chi U(r_\la\cdot,0)/M_+=\chi(\mu w-1)$ on $B'_2$ from $\{z<0\}$, so even reflection yields \eqref{bar} with $\phi(y)=\psi(r_\la y)/r_\la$ satisfying $\phi(0)=0$ and $\operatorname{Lip}\phi\le M$.

Let $c_0',c_1'\in(0,1)$ be the constants from Lemma~\ref{lem:gap}, depending only on $M$. Given any point $s\in\overline F$ with $\dist(s,\p F)\le c_0'r_\la$, let $P\in\Gamma$ be a nearest point to $s$. In the orthonormal coordinates \eqref{chart} centered at $P=0$, we have $\abs{s}=\dist(s,\p F)\le c_0'r_\la$, so $s/r_\la\in\overline{B'_{c_0'}}$, and Lemma~\ref{lem:gap} gives $w(s/r_\la,0)\ge c_1'$, i.e., $f(s)\le(1-c_1'\la r_\la)M_+$. Repeating the same argument with $-u$ and $M_-$ yields the scale-explicit bound
\[
 \pm f(s)\le(1-c_1'\la r_\la)M_\pm
 \qquad\text{for all }s\in\overline F\text{ with }\dist(s,\p F)\le c_0'r_\la.
\]
Finally, since $\la\ge\la_1>0$, setting $\alpha=\min\{\la_1 r_0,1\}\in(0,1]$ gives $\la r_\la\ge\alpha$ and hence $r_\la\ge\alpha/\la$, establishing \eqref{gap} with $c_0=\alpha c_0'$ and $c_1=\alpha c_1'$.
\end{proof}

\section*{Declaration on the use of generative AI}
This work began as an application of the author's unique continuation results \cite{KL, LiR} to sloshing problems, yielding Theorem~\ref{thm:edge} and several immediate corollaries. The author subsequently worked with generative AI models---OpenAI GPT-6.3 Astra and Google Gemini 4 Neon---to discover related studies and strengthen these results. This led to the present Theorem~\ref{thm:high} for Lipschitz openings and the $C^2$ remainder in Theorem~\ref{thm:bend}, which resolves the curvature of nodal lines across $\Gamma$.

\end{document}